\documentclass{amsart}

\usepackage{amsmath,amssymb,mathtools,amsthm}
\usepackage{stmaryrd}
\usepackage{stix}
\usepackage{xspace}
\usepackage{url}
\usepackage{hyperref}
\usepackage{mathpartir}
\usepackage{tikz}
\usetikzlibrary{positioning}

\newtheorem{proposition}{Proposition}
\newtheorem{lemma}{Lemma}
\newtheorem{theorem}{Theorem}
\theoremstyle{definition}
\newtheorem{definition}{Definition}
\newtheorem{assumption}{Assumption}
\newtheorem{example}{Example}
\theoremstyle{remark}
\newtheorem{notation}{Notation}
\newtheorem*{ack}{Acknowledgment}

\newcommand{\entails}{\to}
\newcommand{\Basis}{\mathcal{B}}
\newcommand{\MANY}[1]{\overline{{#1}}}
\newcommand{\Ax}{\ensuremath{\mathrm{Ax}}\xspace}
\newcommand{\TRD}{\ensuremath{\mathbf{TRD}}\xspace}
\newcommand{\TRDS}{\ensuremath{\mathbf{TRDS}}\xspace}
\newcommand{\EmpSeq}{\epsilon}
\DeclareMathOperator{\ar}{\mathrm{ar}}
\newcommand{\RuleName}[1]{\textup{\textrm{#1}}}
\newcommand{\RAx}{\RuleName{ax}\xspace}
\newcommand{\RRe}{\RuleName{re}\xspace}
\newcommand{\RSy}{\RuleName{sy}\xspace}
\newcommand{\RTr}{\RuleName{tr}\xspace}
\newcommand{\RCo}{\RuleName{co}\xspace}
\newcommand{\RSub}{\RuleName{sub}\xspace}
\newcommand{\RId}{\textsc{Id}\xspace}
\newcommand{\RCut}{\textsc{Cut}\xspace}

\newcommand{\Prf}{\mathrm{Prf}}
\newcommand{\DPrf}{\mathrm{DPrf}}
\newcommand{\Con}{\mathrm{Con}}
\newcommand{\DCon}{\mathrm{DCon}}
\newcommand{\ntree}{\nvdash_{\mathrm{tree}}}
\newcommand{\ndag}{\nvdash_{\mathrm{dag}}}
\newcommand{\Axp}{\ensuremath{\Ax^{+}}\xspace}
\newcommand{\Fp}{\mathcal{F}^{+}}
\newcommand{\kk}{\mathsf{k}}
\newcommand{\Tg}{\mathcal{T}}

\newcommand{\Inst}{\mathrm{Inst}_\Ax}
\DeclareMathOperator{\ind}{ind}

\newcommand{\PET}{\ensuremath{\mathbf{PET}}\xspace}

\newcommand{\Sot}{\ensuremath{S^1_2}\xspace}
\newcommand{\Defs}{\mathrm{Def}}
\newcommand{\NiceWF}{\mathrm{NiceWF}}
\DeclareMathOperator{\hd}{hd}
\newcommand{\Hd}{\mathcal{H}}
\newcommand{\Rem}{\mathrm{Rem}}
\newcommand{\Kept}{\mathrm{Kept}}

\newcommand{\src}{\mathrm{src}}
\newcommand{\sig}{\mathrm{sig}}
\newcommand{\rhs}{\mathrm{rhs}}
\newcommand{\NF}{\mathrm{HF}}
\newcommand{\tn}[1]{\tau_{#1}}
\newcommand{\isnd}{\doteq}
\newcommand{\FormC}{\textup{(C)}\xspace}
\newcommand{\FormE}{\textup{(R$_{\EmpSeq}$)}\xspace}
\newcommand{\FormB}{\textup{(R$_{\beta}$)}\xspace}

\newcommand{\hgt}{\mathrm{ht}}
\newcommand{\Inv}{\mathrm{Inv}}

\newcommand{\Step}{\mathrm{Step}}
\newcommand{\key}{\mathrm{key}}
\newcommand{\ST}{\mathrm{ST}}

\newcommand{\DPrfT}{\DPrf_{\mathbf{TRD}}}
\newcommand{\epscl}[1]{{#1}^{\circ}}
\newcommand{\Deps}{D^{\circ}}
\newcommand{\simeps}{\simeq^{\circ}}

\newcommand{\PrfS}{\Prf_{S}}
\newcommand{\InstP}{\mathrm{Inst}_{\Axp}}
\newcommand{\Defsp}{\Defs^{+}}
\newcommand{\pe}{p_{\EmpSeq}}
\newcommand{\clm}[2]{{#1}[{#2}]}
\newcommand{\rhoeps}{\rho^{\circ}}

\title[DAG-like equational derivations and propositional logic with recursive definitions]{Consistency of DAG-like equational derivations and of propositional logic with recursive definitions in bounded arithmetic}

\author{Yoriyuki Yamagata}

\begin{document}

\begin{abstract}
Beckmann proved that the theory $S^1_2$ of bounded arithmetic proves the consistency of the equational theory of closed terms built from recursively defined function symbols, with respect to tree-like derivations,
and left open whether the same holds for DAG-like derivations, in which a derived equation can be used as a premise any number of times.
We partially answer this question, for recursive definitions that depend on each other in a well-founded way, which include the defining equations of the function symbols of Cook's $\mathrm{PV}$.
For such a set $\Ax$ of definitions, we denote this equational theory by $\PET(\Ax)$.
We show that, for distinct binary strings $c$, $c'$, $S^1_2$ proves that no DAG-like derivation of $\PET(\Ax)$ derives $c = c'$.
The proof builds a congruence on the subterms of a derivation by a polynomially long sequence of merges of classes,
and a lexicographic path order on terms with shared subterms shows that the merges keep a graph on the classes acyclic.
As applications, we show that $S^1_2$ proves the same for DAG-like proofs of $\TRD(\Ax)$,
classical propositional logic over equations with the rules of $\PET(\Ax)$ as initial sequents,
and for tree-like proofs of $\TRDS(\Ax)$, which adds a substitution rule on whole sequents.
\end{abstract}

\maketitle

\section*{Introduction}

Whether the hierarchy of the theories $S^i_2$ of bounded arithmetic is proper is a major open problem,
and consistency statements are natural candidates for sentences that separate its levels.
For example, the version of $\mathrm{PV}$ in \cite{buss:ignjatovic:95} does not prove the consistency of its induction-free fragment $\mathrm{PV}^-$ \cite{buss:ignjatovic:95}.
$\mathrm{PV}^-$ is a sequent calculus over quantifier-free formulas with inequalities and a substitution rule on whole sequents,
whose axioms are $\mathrm{BASIC}^e$ and the defining equations of the polynomial-time functions by limited recursion on notation \cite{buss:ignjatovic:95}.

Takeuti conjectured that $S_2$ does not prove the consistency of the equational theory of closed terms of the language of $S_2$ with rules based on recursive definitions \cite{CloteKrajicek1993}.
Beckmann refuted this conjecture.
For a set $\Ax$ of recursive axioms that satisfies natural conditions,
$S^1_2$ proves the consistency of the equational theory $\mathrm{EqT}(\Ax)$ of closed terms, whose derivations are tree-like \cite{Beckmann2002}.
With a substitution rule, the consistency of tree-like derivations of the pure equational theory with substitution $\mathrm{PETS}(\Ax)$, which has open terms, is also provable in $S^1_2$ \cite{BeckmannYamagata2025}.
Whether Beckmann's result holds for \emph{DAG-like} derivations, in which a derived equation may be used as a premise any number of times, was left open \cite{Beckmann2002}.

Our first result (Theorem~\ref{s12:thm}) partially answers this question, for the axioms of Definition~\ref{def:nice}.
Unlike the recursive axioms of \cite{Beckmann2002}, they require the definitions to depend on each other in a well-founded way.
For example, the defining equations of the function symbols of $\mathrm{PV}$ \cite{Cook1975}, with the digits $0$, $1$ in place of the dyadic digits $1$, $2$, have this form.

We require that the definitions are given by a polynomial-time presentation (Definition~\ref{def:pres}), as the definitions of $\mathrm{PV}$ are given by the codes of its function symbols,
and that $S^1_2$ proves that the presented definitions have this form.
These are conditions on $\Ax$, and they correspond to the assumptions of \cite{Beckmann2002} on the coding of the axioms.
Symbols, terms and derivations are coded in a natural way (Assumption~\ref{s12:def-hyp}).
Then, for distinct binary strings $c$, $c'$, $S^1_2$ proves that no DAG-like derivation of $\PET(\Ax)$ derives $c = c'$,
and in particular $S^1_2$ proves $\DCon(\PET)$.

In ordinary mathematics this follows from the standard model, but the values of the terms of a derivation can be exponentially long in its length.
Our proof works with the subterms of the derivation.
Starting from the identity, it merges two classes at a time,
and obtains a congruence on the subterms that contains the axiom instances of the derivation and keeps distinct binary strings in different classes.
Each class has a head form, a closed term given by a node of a term DAG of polynomial size.
A lexicographic path order on term DAGs, under which every axiom instance decreases, shows that the merges keep a graph on the classes acyclic.
Section~\ref{st:sec-idea} compares this proof with a proof by rewriting, which lies outside $S^1_2$.

$\TRD(\Ax)$, the \emph{theory with recursive definitions}, is classical propositional logic over equations, formulated as a sequent calculus with \RCut
whose initial sequents are the axioms and the equality rules of $\PET(\Ax)$.
$\TRDS(\Ax)$ adds a substitution rule on whole sequents, which it shares with $\mathrm{PV}^-$ of \cite{buss:ignjatovic:95}.
$\mathrm{PV}^-$ has in addition inequalities, the axioms $\mathrm{BASIC}^e$ and bounds on recursion.
$S^1_2$ proves that no DAG-like proof of $\TRD(\Ax)$ derives $c = c'$ (Theorem~\ref{sb:thm-dag}).
It also proves that no tree-like proof of $\TRDS(\Ax)$ derives $c = c'$ (Theorem~\ref{sb:thm-A}).
In particular $S^1_2$ proves $\DCon(\TRD)$, $\Con(\TRD)$ and $\Con(\TRDS)$.
For $\TRD(\Ax)$, Theorem~\ref{s12:thm} is applied to a derivation of $\PET(\Ax)$ whose axiom instances are those of the proof with every variable replaced by $\EmpSeq$ (Section~\ref{sec:trd-dag}).
In a tree-like proof of $\TRDS(\Ax)$, the substitutions on the path from a node to the root compose to one substitution.
The composed terms can be exponentially long, but they are given by the nodes of a term DAG whose size is bounded by the length of the proof.
The proof names these nodes by new constants with defining equations, to which Theorem~\ref{s12:thm} is applied (Section~\ref{sec:trds-truth}).

Section~\ref{sec:systems} defines $\PET(\Ax)$ and states the assumptions, Section~\ref{sec:dcon} proves Theorem~\ref{s12:thm},
Section~\ref{sec:trd} defines $\TRD(\Ax)$ and $\TRDS(\Ax)$, and Section~\ref{sec:trds} proves Theorems~\ref{sb:thm-dag} and~\ref{sb:thm-A}.

\section{The equational theory \PET}\label{sec:systems}

\subsection{Terms, equations and axioms}\label{sec:terms}

\begin{definition}[Terms and equations]\label{def:terms}
A set $\mathcal{F}$ of function symbols, each $f \in \mathcal{F}$ with an arity $\ar(f) \ge 0$,
and a countable set $\mathcal{X}$ of variables are fixed.
Every function symbol and every variable has an \emph{index}, a binary string;
distinct function symbols have distinct indices, and so do distinct variables.
Terms, closed terms and the simultaneous substitution $t[\MANY{u}/\MANY{x}]$ are as usual.
The \emph{length} $\mathbf{l}(s)$ of a function symbol or variable $s$ is the length of its index plus $1$.
The \emph{length} $\mathbf{l}(t)$ of a term $t$ is the sum of the lengths of the occurrences of function symbols and variables in $t$, and the \emph{size} of $t$ is the number of these occurrences.
For a finite set $X$, $\#X$ is its number of elements; $|w|$ is the length of a binary string $w$.

An \emph{equation} is $t = u$ with $t, u$ closed terms; equations are denoted $e, e_0, e_1, \ldots$, and $\mathbf{l}(t = u) = \mathbf{l}(t) + \mathbf{l}(u) + 1$.
If $t$ or $u$ contains a variable, $t = u$ is an \emph{open equation}.
An open or closed equation $e$ is an \emph{instance} of an open or closed equation $t = u$
if $e$ is $t[\MANY{v}/\MANY{x}] = u[\MANY{v}/\MANY{x}]$
for some variables $\MANY{x}$ and terms $\MANY{v}$.
The set $\mathcal{F}$ contains the \emph{constructors} $\EmpSeq$, $0$ and $1$, with $\ar(\EmpSeq) = 0$ and $\ar(0) = \ar(1) = 1$, and $\Basis = \{\EmpSeq, 0, 1\}$;
$0t$ and $1t$ stand for $0(t)$ and $1(t)$.
A \emph{closed term over $\Basis$}, which represents a binary string, is a closed term whose function symbols are all in $\Basis$.
A \emph{congruence}\label{def:cong} on a finite set $T$ of terms is an equivalence relation $Q$ on $T$ such that $g(\MANY{s}), g(\MANY{s}') \in T$ and $s_i \mathrel{Q} s'_i$ for all $i$ imply $g(\MANY{s}) \mathrel{Q} g(\MANY{s}')$.
\end{definition}

\begin{definition}[Nice axioms]\label{def:nice}
Let $\Ax$ be a set of open or closed equations.
For $f \in \mathcal{F} \setminus \Basis$, let $\Ax_f$ be the set of members of $\Ax$ whose left-hand side is of the form $f(\ldots)$,
and let $\mathcal{F}_\Ax$ be the set of $f \in \mathcal{F} \setminus \Basis$ with $\Ax_f \ne \emptyset$.
$\Ax$ is a set of \emph{nice axioms} if every member of $\Ax$ belongs to $\Ax_f$ for some $f \in \mathcal{F} \setminus \Basis$,
and for every $f \in \mathcal{F}_\Ax$ one of the following holds.
\begin{enumerate}
\item \emph{Composition}: $\Ax_f$ has exactly one member, and it has the form
  \begin{equation}\label{eq:nice-comp}
    f(y_1, \ldots, y_n) = t,
  \end{equation}
  where $n = \ar(f) \ge 0$, $y_1, \ldots, y_n$ are distinct variables, $f$ does not occur in $t$, and every variable of $t$ is one of $y_1, \ldots, y_n$.
\item \emph{Recursion}: $\ar(f) = n + 1$, and $\Ax_f$ consists of exactly three members, one of each of the forms
  \begin{equation}\label{eq:nice-rec}
  \begin{gathered}
    f(\EmpSeq, y_1, \ldots, y_n) = g(y_1, \ldots, y_n), \\
    f(0x, y_1, \ldots, y_n) = h_0(x, y_1, \ldots, y_n, f(x, y_1, \ldots, y_n)), \\
    f(1x, y_1, \ldots, y_n) = h_1(x, y_1, \ldots, y_n, f(x, y_1, \ldots, y_n)),
  \end{gathered}
  \end{equation}
  where $x, y_1, \ldots, y_n$ are distinct variables and $g, h_0, h_1 \in \mathcal{F}$ have the arities $n$, $n + 2$ and $n + 2$.
\end{enumerate}
In the first case $f$ is \emph{defined by composition}, and in the second \emph{defined by recursion}.
The \emph{argument variables} of a member $l_{\mathrm{ax}} = r_{\mathrm{ax}}$ of $\Ax_f$ are the variables of $l_{\mathrm{ax}}$, in the order of their occurrence.
Let $\MANY{x}$ be the list of the argument variables.
The member is then written $l_{\mathrm{ax}}(\MANY{x}) = r_{\mathrm{ax}}(\MANY{x})$, and a subterm $s$ of $l_{\mathrm{ax}}$ or of $r_{\mathrm{ax}}$ is written $s(\MANY{x})$.
For a list $\MANY{v}$ of terms of the same length as $\MANY{x}$, $s(\MANY{v})$ is the term $s[\MANY{v}/\MANY{x}]$.
For $f \in \mathcal{F}_\Ax$ and $g \in \mathcal{F} \setminus \Basis$, $g$ \emph{occurs in the definition of} $f$ if $g \ne f$ and $g$ occurs in the right-hand side of a member of $\Ax_f$.
$\Ax$ is \emph{well-founded} if $\ind(g) < \ind(f)$ whenever $g$ occurs in the definition of $f$,
where indices are compared first by length and then lexicographically.
\end{definition}

These are the forms of the defining equations of the function symbols of $\mathrm{PV}$ \cite{Cook1975}, without the bounds on recursion and with the digits $0$, $1$ in place of Cook's dyadic digits $1$, $2$.
A set of nice axioms in this sense is a set of nice axioms in the sense of \cite{BeckmannYamagata2025}.

\begin{definition}[Presentation]\label{def:pres}
A \emph{presentation} of $\Ax$ is a polynomial-time function $\Defs$ which assigns to each $f \in \mathcal{F} \setminus \Basis$ a finite list $\Defs(f)$ of open or closed equations,
such that the outermost symbol of the left-hand side of each member of $\Defs(f)$ is $f$,
and $\Ax = \bigcup_{f \in \mathcal{F} \setminus \Basis} \Defs(f)$.
Given a presentation, the predicate $\Inst$ is defined by
\begin{equation}\label{eq:inst}
  \begin{aligned}
  \Inst(e) :\iff{} & \text{the outermost symbol } f \text{ of the left-hand side of } e \text{ is in } \mathcal{F} \setminus \Basis \\
  & \text{and } e \text{ is an instance of a member of } \Defs(f).
  \end{aligned}
\end{equation}
\end{definition}

The presentation corresponds to the assumptions of \cite{Beckmann2002} on the coding of the axioms,
and it is one form of the convention of $\mathrm{PV}$ that the code of a function symbol contains its definition \cite{Cook1975}.

\subsection{\PET and the consistency of DAG-like derivations}\label{sec:pet}

$\PET(\Ax)$ derives equations by the rules \RAx, \RRe, \RSy, \RTr, \RCo below;
these are the rules of $\mathrm{EqT}(\mathcal{F}, \Ax)$ of \cite{Beckmann2002}, which is defined there for its nice axioms.
We call $\PET(\Ax)$ the pure equational theory of $\Ax$, after $\mathrm{PETS}(\Ax)$ of \cite{BeckmannYamagata2025}, from which it differs as follows.
It has no substitution rule, and its equations are closed.
Its rule \RAx derives the instances of the axioms by arbitrary closed terms, where that of $\mathrm{PETS}(\Ax)$ derives the injective renamings of the axioms.
Its rule \RCo replaces the arguments of one function symbol, where that of $\mathrm{PETS}(\Ax)$ replaces a term in an arbitrary context.
Its derivations are DAG-like in general, where those of \cite{BeckmannYamagata2025} are trees.

A derivation is a directed acyclic graph of equations, in which a node may be a premise of several nodes.

\begin{definition}[Derivations of \PET]\label{def:dag}
A \emph{DAG-like derivation} $D$ of \PET consists of a finite set of \emph{nodes}, one of which is the \emph{root} of $D$, and, for each node $\alpha$, a rule $r_\alpha \in \{\RAx, \RRe, \RSy, \RTr, \RCo\}$, an equation $e_\alpha$ and a finite sequence of nodes of $D$, the \emph{premises} of $\alpha$.
It is required that the relation ``is a premise of'' has no cycle and that every node $\alpha$ is an instance of its rule, as follows.
\begin{align}
  \RAx:\ & \alpha \text{ has no premises, and } \Inst(e_\alpha). \notag\\
  \RRe:\ & \alpha \text{ has no premises, and } e_\alpha \text{ is } t = t. \notag\\
  \RSy:\ & \alpha \text{ has one premise, with the equation } t = u, \text{ and } e_\alpha \text{ is } u = t. \notag\\
  \RTr:\ & \alpha \text{ has two premises, with the equations } t = v \text{ and } v = u, \text{ and } e_\alpha \text{ is } t = u. \notag\\
  \RCo:\ & \alpha \text{ has } \ar(f) \text{ premises, with the equations } t_1 = u_1, t_2 = u_2, \ldots, \text{ and } e_\alpha \text{ is } f(\MANY{t}) = f(\MANY{u}).
  \label{eq:dag-rules}
\end{align}
A node with the rule \RAx is an \emph{\RAx node}, and likewise for the other rules.
The \emph{equations of $D$} are the equations of its nodes, and the \emph{conclusion} of $D$ is the equation of its root.
$D$ is \emph{tree-like} if the root is a premise of no node, and every other node is a premise of exactly one node and occurs exactly once among the premises of that node.
The \emph{height} of a node is $0$ if the node has no premises, and otherwise $1$ plus the largest height of its premises.
For an equation $e_0$ let
\begin{align}
  \DPrf(D, e_0) &:\iff D \text{ is a DAG-like derivation of \PET with the conclusion } e_0, \label{eq:dprf}\\
  \PET \ndag e_0 &:\iff \forall D\ \neg \DPrf(D, e_0), \label{eq:dcon}\\
  \DCon(\PET) &:\iff \PET \ndag 0\EmpSeq = 1\EmpSeq. \label{eq:dcon-pet}
\end{align}
\end{definition}

\subsection{Bounded arithmetic and codes}\label{sec:codes}

This subsection collects the assumptions on $\Ax$ and on codes and the conventions for proofs in $\Sot$.
$S^1_2$ is the theory of \cite{Buss1986}.
The polynomial-time functions are $\Sigma^b_1$-definable in $S^1_2$ \cite[Corollary~5.8]{Buss1986}, and
adding function symbols for $\Sigma^b_1$-defined functions gives a conservative extension, in which every $\Sigma^b_1$ formula of the extended language is equivalent to a $\Sigma^b_1$ formula of the original language, and likewise for $\Pi^b_1$ \cite[Theorem~2.2, Corollary~2.3]{Buss1986}.
So, as in \cite{BeckmannYamagata2025}, we extend the language of $S^1_2$ by a function symbol for every polynomial-time function.
Then every polynomial-time predicate is $\Delta^b_1$ in $S^1_2$, and
$S^1_2$ proves length induction ($\mathrm{LIND}$) for $\Sigma^b_1$ formulas \cite[Theorem~2.6]{Buss1986}, hence for $\Delta^b_1$ formulas.

\begin{assumption}\label{s12:def-hyp}
The natural coding of symbols, terms, equations and derivations of \PET and of term DAGs as strings over a finite alphabet, with every symbol written by its index, has the properties (A0) and (A3) below.
We fix a coding with these properties.
(A1) and (A2) are conditions on $\Ax$, as noted in the Introduction.
\begin{enumerate}
\item[(A0)] Symbols, terms, equations and derivations of \PET, term DAGs with labels in $\mathcal{F}$ (Definition~\ref{s12:def-dag}), and the finite sets, sequences and maps of them, are coded by binary strings, and $|O|$ is the length of the code of an object $O$.
  The \emph{components} of a term are its outermost symbol and its arguments, those of an equation its two sides, those of a derivation its nodes and its root, those of a node of a derivation its rule, its equation and its premises, those of a term DAG its nodes, those of a node of a term DAG its label and its children, and those of a nonempty finite sequence its initial part and its last entry.
  A finite set or map is coded as the sequence, without repetition and in the order of the codes, of its elements or of its pairs of an argument and a value.
  The set of the objects of each kind, the arity and the index of a symbol, membership in $\mathcal{F} \setminus \Basis$, the components of an object, the height of a node, and the substitution $t[\MANY{u}/\MANY{x}]$ are polynomial-time in the codes.
  For each kind of object, the map that forms an object from its components is polynomial-time, and $\Sot$ proves that this map and the map that takes the components of an object are inverse to each other.
  $\Sot$ also proves that distinct symbols have distinct indices, and the clauses that define the height and the substitution, by which the substitution replaces $x_i$ by $u_i$ and commutes with the function symbols.
\item[(A1)] $\Ax$ has a presentation $\Defs$, and $\Inst$ is defined from it by \eqref{eq:inst}.
\item[(A2)] $\Sot$ proves $\forall f \in \mathcal{F} \setminus \Basis\ \NiceWF(f, \Defs(f))$.
  $\NiceWF(f, X)$ is the polynomial-time predicate:
  $X = \emptyset$, or $X$ consists of one equation of the form~\eqref{eq:nice-comp}, or of three equations of the forms~\eqref{eq:nice-rec};
  and every $g \in \mathcal{F} \setminus \Basis$ with $g \ne f$ occurring in a right-hand side of a member of $X$ satisfies $\ind(g) < \ind(f)$, compared as in Definition~\ref{def:nice}.
\item[(A3)] The \emph{length} $\mathbf{l}(D)$ of a derivation $D$ of \PET is the sum of the lengths of the equations of its nodes and of the numbers of its nodes and of their premises.
  The length of a term DAG is the sum of the lengths of its labels and of the numbers of its nodes and children, and the length of a finite set, sequence or map is the sum of the lengths of its members and of their number.
  There is a polynomial $p$ such that every term, equation and derivation $O$ of \PET, every term DAG $O$, and every finite set, sequence and map $O$ of them satisfies $\mathbf{l}(O) \le |O| \le p(\mathbf{l}(O))$.
\end{enumerate}
(A0)--(A3) are assumed throughout the paper, for an arbitrary $\mathcal{F}$, $\Ax$ and $\Defs$ that satisfy them.
Section~\ref{sec:trds} applies Section~\ref{sec:dcon} to a second choice, which also satisfies them.
\end{assumption}

By (A2) and the soundness of $\Sot$, $\Ax$ is a well-founded set of nice axioms.
The predicate $\DPrf$ \eqref{eq:dprf} is polynomial-time, hence $\Delta^b_1$ in $S^1_2$, and $\PET \ndag e_0$ \eqref{eq:dcon} is a $\forall\Pi^b_1$ sentence.

\begin{notation}[Lemmas in $\Sot$]\label{s12:def-conv}
A lemma, proposition or theorem with the heading [$\Sot$] asserts that its statements are provable in $\Sot$ for all values of their free variables.
The lemmas of Sections~\ref{st:sec-ax}--\ref{st:sec-inv} are of this kind, and their heading is omitted.
The objects that Sections~\ref{sec:dcon}--\ref{sec:trds} define from a derivation are finite sets, maps, sequences, derivations and term DAGs, and the lengths of their codes are polynomial in the length of the code of the derivation and of the given term DAGs.
The functions and predicates that these sections define are polynomial-time, and they are given by function symbols of $\Sot$.
In the proofs, ``induction'' stands for $\Delta^b_1$-LIND on a number bounded by such a length.
The inductions on the height of a node and on the size of a term are of this kind.
The assumed properties of the codes are used without mention.
\end{notation}

\section{$\DCon(\PET)$ in $S^1_2$}\label{sec:dcon}\label{sec:st}

This section proves in $\Sot$ that a DAG-like derivation of \PET does not derive $c = c'$ for distinct closed terms $c$, $c'$ over $\Basis$ (Theorem~\ref{s12:thm}).
In ordinary mathematics this follows from the standard model, but the values of the terms of a derivation can be exponentially long in its length.
The proof below works only with the subterms of the derivation and with terms with shared subterms, given by term DAGs of polynomial size (Definition~\ref{s12:def-dag}).

\begin{definition}[$\ST(D)$ and $L$]\label{st:def-set}
Throughout this section, $D$ is a DAG-like derivation of \PET (Definition~\ref{def:dag}), with an arbitrary conclusion.
$\ST(D)$ is the set of the subterms of the terms of the equations of $D$.
$L$ is the set of the left-hand sides of the equations at the \RAx nodes of $D$, that is, of the axiom instances of $D$.
\end{definition}

A subterm with several occurrences in $D$ is one member of $\ST(D)$, and with the arguments of a term as its children, $\ST(D)$ is itself a term DAG in the sense of Definition~\ref{s12:def-dag}.

\subsection{Outline of the proof}\label{st:sec-idea}

It suffices to obtain a congruence on $\ST(D)$ that contains the axiom instances of $D$ and does not relate two distinct closed terms over $\Basis$,
since every equation of $D$ lies in such a congruence, by induction on the height of its node (Theorem~\ref{st:thm} (T1), (T3)).

We first sketch a proof by rewriting; the proofs below are independent of the sketch.
Read every axiom $l_{\mathrm{ax}} = r_{\mathrm{ax}}$ as a rule $l_{\mathrm{ax}} \to r_{\mathrm{ax}}$ on closed terms.
(a) Every axiom instance decreases in the lexicographic path ordering for a precedence in which the outermost symbol of the left-hand side of an axiom is greater than the other symbols of the axiom (as in Lemma~\ref{st:lem-ax}).
This ordering is a simplification ordering \cite[Theorem~22]{Dershowitz1987}, and it is well-founded because the precedence is well-founded \cite[Theorem~24]{Dershowitz1987}.
Hence $\to$ terminates \cite[Theorem~6]{Dershowitz1987}.
(b) $\to$ is confluent, since every variable occurs at most once in a left-hand side and left-hand sides do not overlap, so that every finite set of the rules is an orthogonal term rewrite system and hence confluent \cite{BeckmannMoser2024}.
(c) By (a) and (b), every closed term has exactly one normal form, the relation ``has the same normal form as'' is a congruence that contains every axiom instance, and a closed term over $\Basis$ is its own normal form.
This proof lies outside $\Sot$, since the normal forms are in general outside $\ST(D)$, their sizes exceed every polynomial in the length of $D$, and (a) and (b) are statements about all terms.

The proof below starts from the identity on $\ST(D)$ and merges two classes at a time.

\begin{definition}[Forced pairs and merges]\label{st:def-merge}
Let $\sim$ be an equivalence relation on $\ST(D)$, and let $[u]$ be the class of $u$.
A \emph{forced pair} of $\sim$ is a pair $(u, u')$ of members of $\ST(D)$ with $u \not\sim u'$ that satisfies one of the following.
\begin{enumerate}
\item[(F1)] $u = u'$ is the equation at an \RAx node of $D$.
  Then $(u, u')$ is an \emph{axiom pair}.
\item[(F2)] $u$ and $u'$ have the same outermost symbol, and their arguments are related by $\sim$, argument by argument.
  Then $(u, u')$ is a \emph{congruence pair}.
\end{enumerate}
The \emph{merge} of $\sim$ at a forced pair $(u, u')$ is the equivalence relation $\sim'$ with $w \sim' w'$ if and only if $w \sim w'$ or $w, w' \in [u] \cup [u']$.
\end{definition}

A sequence of merges that starts from the identity has fewer than $\#\ST(D)$ merges, and
a relation without forced pairs is a congruence that contains the axiom instances of $D$.
Example~\ref{st:ex-run} shows a sequence of merges.
What has to be shown is that the merges keep distinct closed terms over $\Basis$ in different classes.

For this, each relation of the sequence carries further data, which fix the order of the merges and support an invariant (Definitions~\ref{st:def-state} and~\ref{st:def-step}).
Each class has a \emph{head signature}, a function symbol together with a class for each of its arguments.
The members of the class with this outermost symbol and with arguments in these classes are its \emph{head terms}, and every other member has a \emph{source}, the left-hand side of an axiom instance of $D$.
In terms of the rewriting sketched above, the head signature plays the role of the outermost layer of a normal form of the class.
A head term is a member whose outermost layer is already of this form.
The source of another member $u$ is a redex for $u$: it has the outermost symbol of $u$ and arguments in the same classes as those of $u$, and its right-hand side lies in the class of $u$.
At the start every term is a head term.
After the merge at an axiom pair $(l, r)$, the head signature of the new class is that of $[r]$, in the direction of the rule $l \to r$.
After the merge at a congruence pair $(u, u')$ in which $u$ is a head term and $u'$ has a source, the head signature of the new class is that of $[u']$.
At a congruence pair of two head terms, the two classes have the same head signature, and the new class keeps it.
A term whose outermost symbol is a constructor is a head term at every stage, which gives Theorem~\ref{st:thm} (Lemma~\ref{st:lem-cons}).
The merges are made in the order of a \emph{key}, which decreases from the left-hand side of an axiom instance to the subterms of its right-hand side (Lemma~\ref{st:lem-key}).
The facts (a)--(c) are replaced by the following facts about $\ST(D)$.
\begin{enumerate}
\item[(a$'$)] Every axiom instance decreases in the lexicographic path order (Lemma~\ref{st:lem-ax}).
  The inductions range over the finite set $\ST(D)$, in place of the well-foundedness of the order.
\item[(b$'$)] When no forced pair of smaller key remains, two left-hand sides of axiom instances of $D$ with the same outermost symbol and with arguments in the same classes have right-hand sides in the same class (Lemma~\ref{st:lem-K}).
\item[(c$'$)] Every class has a \emph{head form}, the symbol of its head signature applied to the head forms of the classes of its head signature (Definition~\ref{st:def-nf}).
  The left-hand side of an axiom instance, with its arguments replaced by the head forms of their classes, is greater in the lexicographic path order than the head form of the class of the right-hand side (Lemma~\ref{st:lem-lhs}).
  So, in the first two kinds of merges above, the head form of the class whose head signature is kept is less than the head form of the other class.
  Hence a merge creates no cycle among the classes, and the head forms remain defined (Lemma~\ref{st:lem-step}).
\end{enumerate}

\subsection{Axiom instances}\label{st:sec-ax}

Sections~\ref{st:sec-ax}--\ref{st:sec-inv} carry out the outline in $\Sot$ (Notation~\ref{s12:def-conv}).

The path order of Section~\ref{st:sec-dag} compares function symbols by the following precedence, under which the outermost symbol of the left-hand side of an axiom is greater than the other symbols of the axiom (Lemma~\ref{st:lem-set}(1)).

\begin{definition}[Precedence]\label{st:def-prec}
For $g, g' \in \mathcal{F}$, $g \sqsubset g'$ holds if one of the following holds.
\begin{enumerate}
\item Both $g$ and $g'$ are constructors, and $g$ precedes $g'$ in the list $\EmpSeq, 0, 1$.
\item The symbol $g$ is a constructor, and $g'$ is not.
\item Neither $g$ nor $g'$ is a constructor, and the index of $g$ is less than that of $g'$ in the order of Definition~\ref{def:nice}.
\end{enumerate}
$g \sqsupset g'$ means $g' \sqsubset g$.
\end{definition}

The left-hand side of an axiom instance of $D$ determines the instance, which has one of the three forms of \eqref{eq:ax-forms}.

\begin{lemma}\label{st:lem-set}
The relation $\sqsubset$ is a strict total order on $\mathcal{F}$.
Let $f \in \mathcal{F} \setminus \Basis$.
\begin{enumerate}
\item $f' \sqsubset f$ for every function symbol $f' \ne f$ that occurs in the right-hand side of a member of $\Defs(f)$.
\item Let $l \in L$ have the outermost symbol $f$.
  Then exactly one row of
  \begin{equation}\label{eq:ax-forms}
  \begin{array}{llll}
    & \chi & l & r \\
    \FormC & f(\MANY{y}) = t(\MANY{y}) & f(\MANY{v}) & t(\MANY{v}) \\
    \FormE & f(\EmpSeq, \MANY{y}) = g(\MANY{y}) & f(\EmpSeq, \MANY{v}) & g(\MANY{v}) \\
    \FormB & f(\beta x, \MANY{y}) = h_\beta(x, \MANY{y}, f(x, \MANY{y})) & f(\beta d, \MANY{v}) & h_\beta(d, \MANY{v}, f(d, \MANY{v}))
  \end{array}
  \end{equation}
  holds for a unique member $\chi$ of $\Defs(f)$, written with its argument variables $\MANY{y} = y_1, \ldots, y_n$ and $x$ (Definition~\ref{def:nice}), a unique list $\MANY{v} = v_1, \ldots, v_n$ of closed terms and, in the row \FormB, a unique $\beta \in \{0, 1\}$ and closed term $d$.
  Every \RAx node of $D$ whose equation has the left-hand side $l$ has the equation $l = r$, with the term $r$ of the row.
\end{enumerate}
\end{lemma}

\begin{proof}
The first assertion holds since distinct symbols have distinct indices.
The others are immediate from $\NiceWF(f, \Defs(f))$, from \eqref{eq:inst} and from Definition~\ref{st:def-prec}.
\end{proof}

\begin{definition}[$\chi_l$, $\MANY{v}_l$ and $\rhs(l)$]\label{st:def-rhs}
Let $l \in L$, and let $\chi$, $r$, $\MANY{v}$ and $d$ be as in Lemma~\ref{st:lem-set}(2).
Then $\chi_l := \chi$ and $\rhs(l) := r$, and $l$ \emph{has the form} \FormC, \FormE or \FormB according to its row of \eqref{eq:ax-forms}.
The list $\MANY{v}_l$ is $\MANY{v}$ if $l$ has the form \FormC or \FormE, and $d, \MANY{v}$ if $l$ has the form \FormB.
\end{definition}

\subsection{Term DAGs and a path order}\label{st:sec-dag}

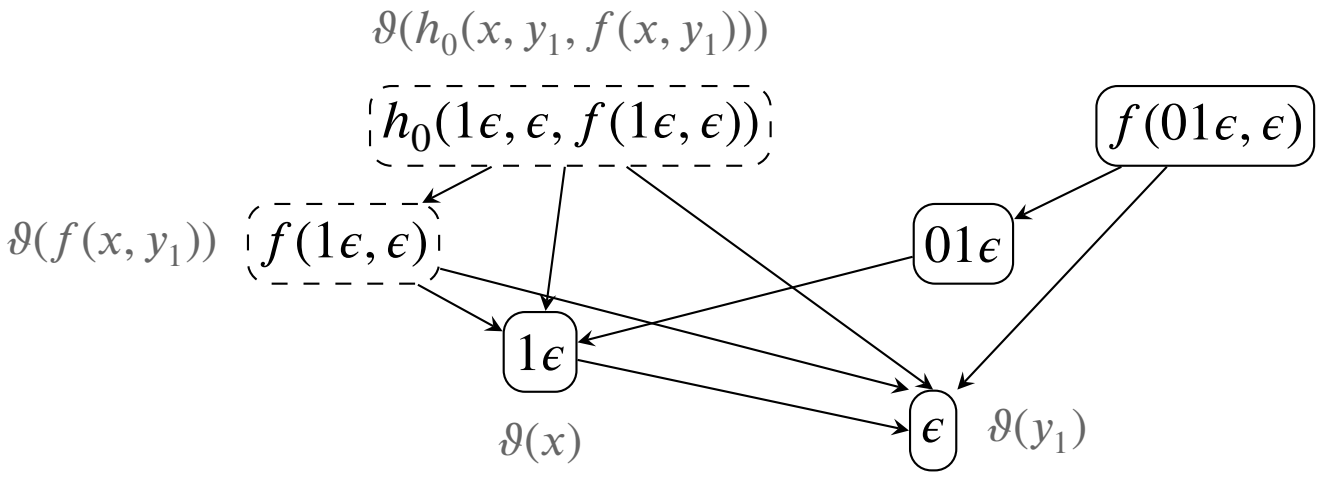
\begin{figure}[ht]
\centering
\begin{tikzpicture}[yscale=0.65,
  nd/.style={draw, rounded corners, inner sep=2pt, minimum height=1.5em},
  nw/.style={nd, dashed},
  th/.style={font=\small, text=black!60},
  ed/.style={->, >=stealth}]
\node[nd] (n0) at (2.4, 0) {$\EmpSeq$};
\node[nd] (n1) at (-0.2, 0.8) {$1\EmpSeq$};
\node[nw] (n2) at (-1.5, 1.9) {$f(1\EmpSeq, \EmpSeq)$};
\node[nd] (n4) at (2.6, 1.9) {$01\EmpSeq$};
\node[nw] (n3) at (0, 3.1) {$h_0(1\EmpSeq, \EmpSeq, f(1\EmpSeq, \EmpSeq))$};
\node[nd] (n5) at (4.2, 3.1) {$f(01\EmpSeq, \EmpSeq)$};
\node[th, right=2pt of n0] {$\vartheta(y_1)$};
\node[th, below=2pt of n1] {$\vartheta(x)$};
\node[th, left=2pt of n2] {$\vartheta(f(x, y_1))$};
\node[th, above=2pt of n3] {$\vartheta(h_0(x, y_1, f(x, y_1)))$};
\draw[ed] (n1) -- (n0.west);
\draw[ed] (n2) -- (n1);
\draw[ed] (n2) -- (n0.north west);
\draw[ed] (n4) -- (n1);
\draw[ed] (n3) -- (n1);
\draw[ed] (n3) -- (n0.north);
\draw[ed] (n3) -- (n2);
\draw[ed] (n5) -- (n4);
\draw[ed] (n5) -- (n0.north east);
\end{tikzpicture}
\caption{A term DAG. Each box is a node and shows its unfolding, and the arrows go to the children.
The dashed nodes are added by the extension of the solid part by $\{h_0(x, y_1, f(x, y_1))\}$ and the map that sends $x$ and $y_1$ to the nodes $1\EmpSeq$ and $\EmpSeq$.
The nodes $f(01\EmpSeq, \EmpSeq)$ and $\vartheta(h_0(x, y_1, f(x, y_1)))$ stand for the two sides of an instance of the axiom $f(0x, y_1) = h_0(x, y_1, f(x, y_1))$.
In the proof of Lemma~\ref{st:lem-ax} they are $\tn{l}$ and $\vartheta_l(r_{\mathrm{ax}})$ for $l = f(01\EmpSeq, \EmpSeq)$.}
\label{fig:subst}
\end{figure}

The head forms of the outline can be exponentially long.
They are given by the nodes of a term DAG of polynomial size, a new notion defined in Definition~\ref{s12:def-dag} below.
A node with the label $g$ and the children $q_1, \ldots, q_k$ stands for the closed term $g(t_1, \ldots, t_k)$, its \emph{unfolding}, where $t_j$ is the unfolding of $q_j$ (Figure~\ref{fig:subst}).
The definitions and proofs below are stated for the nodes, since $\Sot$ has no access to the unfoldings in general.

\begin{definition}[Term DAGs]\label{s12:def-dag}
A \emph{term DAG} $\mathcal{A}$ consists of a finite set of \emph{nodes} and, for each node $p$, a \emph{label} $g_p \in \mathcal{F}$ and a sequence of \emph{children} $c_{p,1}, \ldots, c_{p,\ar(g_p)}$, which are nodes of $\mathcal{A}$.
It is required that the relation ``is a child of'' has no cycle.
We write $p \isnd g(q_1, \ldots, q_k)$ if $p$ has the label $g$ and the children $q_1, \ldots, q_k$.
The \emph{height} $\hgt_{\mathcal{A}}(p)$ of a node $p$ is $0$ if $p$ has no children, and $1 + \max_j \hgt_{\mathcal{A}}(c_{p,j})$ otherwise.
\end{definition}

The following relations are those of the lexicographic path ordering of \cite[Definition~19]{Dershowitz1987} for the precedence $\sqsubset$, with nodes in place of terms.
Dershowitz attributes this ordering to an unpublished note of Kamin and L\'evy (1980).
So $p \approx q$ states that the unfoldings of $p$ and $q$ are equal, and $p \succ q$ that they are related by that ordering.

\begin{definition}[{The path order on a term DAG; cf.\ \cite[Definition~19]{Dershowitz1987}}]\label{s12:def-lpo}
Let $\mathcal{A}$ be a term DAG.
The relations $\approx$ and then $\succ$ on the nodes of $\mathcal{A}$ are defined by recursion on $\hgt_{\mathcal{A}}(p) + \hgt_{\mathcal{A}}(q)$, and $p \succeq q$ stands for $p \succ q$ or $p \approx q$.
$p \approx q$ holds if and only if $g_p = g_q$ and $c_{p,j} \approx c_{q,j}$ for all $j$.
$p \succ q$ holds if and only if one of the following holds:
\begin{itemize}
\item[(LPO1)] $c_{p,i} \succeq q$ for some $i$;
\item[(LPO2)] $g_p \sqsupset g_q$ and $p \succ c_{q,j}$ for all $j$;
\item[(LPO3)] $g_p = g_q$, $p \succ c_{q,j}$ for all $j$, and there is $i$ with $c_{p,j} \approx c_{q,j}$ for $j < i$ and $c_{p,i} \succ c_{q,i}$.
\end{itemize}
\end{definition}

\begin{lemma}[Properties of the path order]\label{s12:lem-lpo}
Let $\mathcal{A}$ be a term DAG.
\begin{enumerate}
\item $\approx$ is an equivalence relation.
\item If $p \approx p'$, then $p \succ q \leftrightarrow p' \succ q$ and $q \succ p \leftrightarrow q \succ p'$.
\item $p \succ c_{p,j}$ for every $j$; if $p \succ q$, then $p \succ c_{q,j}$ for every $j$.
\item If $p \succ q \succ r$, then $p \succ r$.
  If $p \succeq q \succeq r$, then $p \succeq r$, and $p \succ r$ if $p \succ q$ or $q \succ r$.
\item $p \not\succ p$; hence $p \succ q$ implies $q \not\succeq p$.
\item If $g_p = g_q$ and $c_{p,j} \succeq c_{q,j}$ for every $j$, then $p \succeq q$.
\end{enumerate}
\end{lemma}

\begin{proof}
The items are proved in the order (1)--(6), each by induction on the sum of the heights of the nodes of its statement.
(1) and (2) follow from the clauses, since $p \approx p'$ gives $g_{p'} = g_p$ and $c_{p,j} \approx c_{p',j}$ for every $j$.
(3)--(5) are the subterm property, the transitivity and the irreflexivity of the lexicographic path ordering, which hold for terms since it is a simplification ordering \cite[Theorem~22]{Dershowitz1987}.
Their usual proofs for terms are inductions of this form that use that the precedence is a strict order (Lemma~\ref{st:lem-set}), and they apply to nodes, with (1) and (2) where a term is replaced by an equal one.
(6) If $c_{p,j} \approx c_{q,j}$ for all $j$, then $p \approx q$.
Otherwise (LPO1) gives $p \succ c_{q,j}$ for every $j$, and (LPO3), at the least $i$ with $c_{p,i} \succ c_{q,i}$, gives $p \succ q$.
\end{proof}

\begin{definition}[Extensions]\label{s12:def-subst}\label{s12:def-ext}
Let $\mathcal{A}$ be a term DAG, let $T$ be a finite set of terms, and let $Y$ be a finite set of variables that contains the variables of the members of $T$.
Let $R$ be the set of the non-variable subterms of the members of $T$, and let $\vartheta_0$ be a map from $Y$ to the nodes of $\mathcal{A}$.
The \emph{extension} of $\mathcal{A}$ by $T$ and $\vartheta_0$ is the pair $(\mathcal{A}', \vartheta)$ defined as follows.
$\mathcal{A}'$ consists of the nodes of $\mathcal{A}$, with their labels and children, and of one new node for each member of $R$.
$\vartheta$ is the map on $Y \cup R$ that agrees with $\vartheta_0$ on $Y$ and maps each member of $R$ to its new node.
The new node for $t' = g'(t_1, \ldots, t_k) \in R$ has the label $g'$ and the children $\vartheta(t_1), \ldots, \vartheta(t_k)$, that is, $\vartheta(t') \isnd g'(\vartheta(t_1), \ldots, \vartheta(t_k))$.
\end{definition}

An extension adds to $\mathcal{A}$ the nodes that stand for the members of $R$ when each $y \in Y$ is replaced by the unfolding of the node $\vartheta_0(y)$ (Figure~\ref{fig:subst}).

\begin{lemma}[Extensions]\label{s12:lem-subst}
If $(\mathcal{A}', \vartheta)$ is the extension of a term DAG $\mathcal{A}$ by $T$ and $\vartheta_0$, then $\mathcal{A}'$ is a term DAG.
\end{lemma}

\begin{proof}
Every child of the new node for $t' \in R$ is a node of $\mathcal{A}$ or the new node for a proper subterm of $t'$, so the relation ``is a child of'' has no cycle in $\mathcal{A}'$.
\end{proof}

\subsection{States and steps}\label{st:sec-state}

A state consists of an equivalence relation on $\ST(D)$ with the head signatures and the sources of Section~\ref{st:sec-idea}.
The \emph{signature} of a term is the term with each argument replaced by its class.
A congruence relates two terms with the same signature, and a congruence pair (Definition~\ref{st:def-merge}) is a pair of unrelated terms with the same signature.
A state assigns a signature to each class, its head signature, and the head terms are the terms whose signature is the head signature of their class.
By (I1), every other member of a class has the signature of the left-hand side of an axiom instance whose two sides are in the class.
The class graph leads from a class to the classes in its head signature, and by (I3) it has no cycle.

\begin{definition}[States]\label{st:def-state}
Let $\sim$ be an equivalence relation on $\ST(D)$.
The \emph{classes} are the equivalence classes of $\sim$, and $[u]$ is the class of $u$.
A \emph{signature} is a tuple $(g, \delta_1, \ldots, \delta_k)$ of a function symbol $g$ of arity $k$ and classes $\delta_1, \ldots, \delta_k$.
For $u = g(s_1, \ldots, s_k) \in \ST(D)$, the \emph{signature} of $u$ is $\sig(u) := (g, [s_1], \ldots, [s_k])$.

A \emph{state} is a triple $\sigma = ({\sim}, \hd, \src)$ of an equivalence relation $\sim$ on $\ST(D)$, a map $\hd$ that assigns to each class $\gamma$ a signature $\hd(\gamma)$, the \emph{head signature} of $\gamma$, and a map $\src$ from a subset of $\ST(D)$ to $L$.
The \emph{head terms} are the terms $u \in \ST(D)$ with $\sig(u) = \hd([u])$, and $\Hd$ is the set of the head terms.
For $u$ in the domain of $\src$, $\src(u)$ is the \emph{source} of $u$.
The forced pairs, axiom pairs and congruence pairs of $\sigma$ are those of $\sim$ (Definition~\ref{st:def-merge}).
The \emph{class graph} has an edge $\gamma \to \delta$ if $\delta$ is one of the classes of $\hd(\gamma)$.
A \emph{path of $k$ edges from $\gamma_0$} is a sequence of classes $\gamma_0 \to \gamma_1 \to \cdots \to \gamma_k$.
Let $K := 2\#\ST(D)$.
$\Inv(\sigma)$ is the conjunction of the following:
\begin{itemize}
\item[(I1)] every $u \in \ST(D) \setminus \Hd$ has a source, and it satisfies $\src(u) \sim u$, $\sig(\src(u)) = \sig(u)$ and $\src(u) \sim \rhs(\src(u))$;
\item[(I2)] every $u \in \ST(D)$ whose outermost symbol is in $\Basis$ is a head term;
\item[(I3)] the class graph has no path of $K$ edges.
\end{itemize}
\end{definition}

A cycle of the class graph gives paths of every number of edges, so (I3) excludes cycles.
The factor $2$ in $K$ is used in the proof of Lemma~\ref{st:lem-step}.
The merges are made in the order of the following keys, which decrease from the left-hand side of an axiom instance to the subterms of the right-hand side (Lemma~\ref{st:lem-key}):
the first component decreases from $f$ to the other symbols of its axioms, and the second from $f(\beta d, \MANY{v})$ to $f(d, \MANY{v})$.

\begin{definition}[Heights and keys]\label{st:def-key}
Let $\sigma$ be a state that satisfies (I3).
The \emph{height} $\hgt(\gamma)$ is the largest $k$ such that there is a path of $k$ edges from $\gamma$.
The \emph{key} of $u = g(s_1, \ldots, s_k) \in \ST(D)$ is $\key(u) := (g, \hgt([s_1]))$ if $g$ is defined by recursion, and $\key(u) := (g, 0)$ otherwise.
Keys are ordered lexicographically, by $\sqsubset$ in the first component and by $<$ in the second.
The key of a forced pair $(u, u')$ is $\key(u)$.
\end{definition}

\begin{lemma}[Heights]\label{s12:lem-ht}
Let $\sigma$ be a state.
\begin{enumerate}
\item Assume (I3). If $\gamma \to \delta$, then $\hgt(\gamma) > \hgt(\delta)$.
\item Assume (I3). Then $\hgt(\gamma) < \#\ST(D)$ for every class $\gamma$.
\item Let $\mu$ assign to each class a number below $K$ such that $\mu(\gamma) > \mu(\delta)$ for every edge $\gamma \to \delta$.
  Then (I3) holds.
\end{enumerate}
\end{lemma}

A step is the merge at a forced pair of least key.
It names the two merged classes $\Rem$ and $\Kept$: the head signature of the new class is that of $\Kept$.
The members of $\Rem$ that are head terms receive the source $l^\ast$.
By Lemma~\ref{st:lem-safe} below, at least one member of the forced pair is a head term, so the case (M3) is that of a congruence pair of two head terms.

\begin{definition}[Steps]\label{st:def-step}
Fix an arbitrary strict total order $\lhd$ on the pairs of members of $\ST(D)$ that is polynomial-time in $D$.
Let $\sigma = ({\sim}, \hd, \src)$ be a state with the set $\Hd$ of head terms.
If $\sigma$ does not satisfy $\Inv$ or has no forced pair, $\Step(\sigma) := \sigma$.
Otherwise let $P$ be the $\lhd$-least forced pair among the forced pairs of least key.
Classes $\Rem$ and $\Kept$, a set $X \subseteq \ST(D)$ and, except in the case (M3), a member $l^\ast$ of $L$ are given as follows.
\begin{itemize}
\item[(M1)] $P = (l, r)$ is an axiom pair.
  Then $\Rem := [l]$, $\Kept := [r]$, $X := \Hd \cap \Rem$, and $l^\ast := l$.
\item[(M2)] $P$ is not an axiom pair, and exactly one member of $P$ is a head term.
  Let $u$ be the member of $P$ in $\Hd$ and $u'$ the other member.
  Then $\Rem := [u]$, $\Kept := [u']$, $X := \Hd \cap \Rem$, and $l^\ast := \src(u')$.
\item[(M3)] In the remaining cases, let $P = (u, u')$.
  Then $\Rem := [u']$, $\Kept := [u]$, and $X := \emptyset$.
\end{itemize}
Let $\sim'$ be the merge of $\sim$ at $P$ (Definition~\ref{st:def-merge}), and let $Z := \Rem \cup \Kept$.
Let $\varphi$ map $\Rem$ and $\Kept$ to $Z$ and every other class of $\sim$ to itself.
For a signature $(g, \delta_1, \ldots, \delta_k)$ of $\sim$, let $\varphi(g, \delta_1, \ldots, \delta_k)$ be $(g, \varphi(\delta_1), \ldots, \varphi(\delta_k))$.
Then $\Step(\sigma) := ({\sim'}, \hd', \src')$, where $\hd'(\varphi(\gamma)) := \varphi(\hd(\gamma))$ for every class $\gamma \ne \Rem$ of $\sim$, $\src'(w) := l^\ast$ for $w \in X$, and $\src'(w) := \src(w)$ for every $w \notin X$ in the domain of $\src$.
The states $\sigma_t$ are defined by $\sigma_0 := ({=}, \hd_0, \emptyset)$ with $\hd_0(\{u\}) := \sig(u)$, and $\sigma_{t+1} := \Step(\sigma_t)$, and $\simeq_D$ is the relation $\sim$ of $\sigma_{\#\ST(D)}$.\label{s12:def-cong}
\end{definition}

A pair $(l, \rhs(l))$ can be both an axiom pair and a congruence pair, for example for the instance $f(f(c)) = f(c)$ of an axiom $f(y) = y$ when $f(c) \sim c$; such a pair falls under (M1).

\begin{example}\label{st:ex-run}
Let $f$, $g$, $h_0$, $h_1$ be function symbols of the arities $1$, $0$, $2$, $2$ with $g \sqsubset h_0 \sqsubset h_1 \sqsubset f$, and let $\Ax$ consist of
$g = \EmpSeq$, $h_0(x, z) = 1z$, $h_1(x, z) = 0z$, $f(\EmpSeq) = g$, $f(0x) = h_0(x, f(x))$ and $f(1x) = h_1(x, f(x))$.
Let $s := h_0(\EmpSeq, f(\EmpSeq))$ and $s' := h_0(\EmpSeq, g)$.
Let $D$ be the DAG-like derivation of \PET whose \RAx nodes have the equations $f(\EmpSeq) = g$, $g = \EmpSeq$, $s = 1f(\EmpSeq)$ and $f(0\EmpSeq) = s$, and which derives from them
$f(\EmpSeq) = \EmpSeq$, $s = s'$, $1f(\EmpSeq) = 1\EmpSeq$, $f(0\EmpSeq) = 1f(\EmpSeq)$ and $f(0\EmpSeq) = 1\EmpSeq$, with $\EmpSeq = \EmpSeq$ by \RRe.
The node of $f(\EmpSeq) = g$ is used twice, for $f(\EmpSeq) = \EmpSeq$ and for $s = s'$.
Then $\ST(D) = \{\EmpSeq, g, 0\EmpSeq, 1\EmpSeq, f(\EmpSeq), 1f(\EmpSeq), f(0\EmpSeq), s, s'\}$ and $L = \{g, f(\EmpSeq), s, f(0\EmpSeq)\}$.
In $\sigma_0$ the forced pairs are the axiom pairs $(g, \EmpSeq)$, $(s, 1f(\EmpSeq))$, $(f(\EmpSeq), g)$ and $(f(0\EmpSeq), s)$, with the keys
$(g, 0) < (h_0, 0) < (f, 0) < (f, 1)$, where the second component of the last key is the height of $[0\EmpSeq]$.
For a suitable order $\lhd$, the six steps are the following.
\[
\begin{array}{llll}
  \text{case} & \text{forced pair} & \Rem & \Kept \\
  \text{(M1)} & (g, \EmpSeq) & \{g\} & \{\EmpSeq\} \\
  \text{(M1)} & (s, 1f(\EmpSeq)) & \{s\} & \{1f(\EmpSeq)\} \\
  \text{(M1)} & (f(\EmpSeq), g) & \{f(\EmpSeq)\} & \{\EmpSeq, g\} \\
  \text{(M3)} & (1f(\EmpSeq), 1\EmpSeq) & \{1\EmpSeq\} & \{1f(\EmpSeq), s\} \\
  \text{(M2)} & (s', s) & \{s'\} & \{1\EmpSeq, 1f(\EmpSeq), s\} \\
  \text{(M1)} & (f(0\EmpSeq), s) & \{f(0\EmpSeq)\} & \{1\EmpSeq, 1f(\EmpSeq), s, s'\}
\end{array}
\]
The two congruence pairs arise in $\sigma_3$, with the keys $(1, 0) < (h_0, 0)$, and after the step (M2) the source of $s'$ is $\src(s) = s$.
$\sigma_6$ has no forced pair.
Its classes are $\{\EmpSeq, g, f(\EmpSeq)\}$, $\{0\EmpSeq\}$ and $\{1\EmpSeq, 1f(\EmpSeq), s, s', f(0\EmpSeq)\}$,
with the head signatures $(\EmpSeq)$, $(0, [\EmpSeq])$ and $(1, [\EmpSeq])$ and the head terms $\EmpSeq$, $0\EmpSeq$, and $1\EmpSeq$, $1f(\EmpSeq)$, respectively.
\end{example}

\begin{lemma}[Constructors]\label{st:lem-cons}
Assume (I2).
If $\beta s \sim \beta' s'$ with $\beta, \beta' \in \{0, 1\}$, then $\beta = \beta'$ and $s \sim s'$.
$\EmpSeq \sim \beta s$ does not hold.
\end{lemma}

\begin{proof}
By (I2) the terms are head terms, so two of them in the same class have the same signature, the head signature of the class.
The signatures of $\beta s$, $\beta' s'$ and $\EmpSeq$ are $(\beta, [s])$, $(\beta', [s'])$ and $(\EmpSeq)$.
\end{proof}

\begin{lemma}[Keys decrease along axioms]\label{st:lem-key}
Assume $\Inv(\sigma)$.
Let $l \in L$, let $\chi_l$ be $l_{\mathrm{ax}}(\MANY{x}) = r_{\mathrm{ax}}(\MANY{x})$ (Definition~\ref{st:def-rhs}), and let $t'(\MANY{x})$ be a subterm of $r_{\mathrm{ax}}(\MANY{x})$ that is not a variable.
Then $t'(\MANY{v}_l) \in \ST(D)$ and $\key(t'(\MANY{v}_l)) < \key(l)$.
\end{lemma}

\begin{proof}
By \eqref{eq:ax-forms} and Lemma~\ref{st:lem-set}(2), $\rhs(l) = r_{\mathrm{ax}}(\MANY{v}_l)$ is the right-hand side of an equation of $D$, and $t'(\MANY{v}_l)$ is a subterm of it.
Let $f$ be the outermost symbol of $l$ and $f'$ that of $t'$.
If $f' \ne f$, then $f' \sqsubset f$ by Lemma~\ref{st:lem-set}(1).
If $f' = f$, then by \eqref{eq:ax-forms} $l$ has the form \FormB, $l = f(\beta d, \MANY{v})$ and $t'(\MANY{v}_l) = f(d, \MANY{v})$.
By (I2), $\beta d$ is a head term, so $\hd([\beta d]) = \sig(\beta d) = (\beta, [d])$ and $[\beta d] \to [d]$, and Lemma~\ref{s12:lem-ht}(1) gives
$\key(f(d, \MANY{v})) = (f, \hgt([d])) < (f, \hgt([\beta d])) = \key(l)$.
\end{proof}

\begin{lemma}\label{st:lem-K}
Assume $\Inv(\sigma)$ and that no forced pair has key less than $\kappa$.
If $l, l' \in L$, $\sig(l) = \sig(l')$ and $\key(l) = \kappa$, then $\rhs(l) \sim \rhs(l')$.
\end{lemma}

\begin{proof}
Let $f$ be the outermost symbol of $l$ and $l'$.
We first show that $\chi_l = \chi_{l'}$ and that corresponding members of $\MANY{v}_l$ and $\MANY{v}_{l'}$ are in the same class.
Corresponding arguments of $l$ and $l'$ are in the same class, since $\sig(l) = \sig(l')$.
If $f$ is defined by composition, $\Defs(f)$ has one member, and the members of $\MANY{v}_l$ and $\MANY{v}_{l'}$ are the arguments.
If $f$ is defined by recursion, the first arguments of $l$ and $l'$ have a constructor as outermost symbol, and
by Lemma~\ref{st:lem-cons}, both are $\EmpSeq$, or they are $\beta d$ and $\beta d'$ with the same $\beta$ and $d \sim d'$, so $l$ and $l'$ are in the same row of \eqref{eq:ax-forms}.

Let $\chi_l$ be $l_{\mathrm{ax}}(\MANY{x}) = r_{\mathrm{ax}}(\MANY{x})$.
We show $t'(\MANY{v}_l) \sim t'(\MANY{v}_{l'})$ for every subterm $t'(\MANY{x})$ of $r_{\mathrm{ax}}(\MANY{x})$, by induction on the size of $t'$.
If $t'$ is a variable, the two terms are corresponding members of $\MANY{v}_l$ and $\MANY{v}_{l'}$.
Let $t' = f'(t_1, \ldots, t_k)$.
The induction hypothesis gives $\sig(t'(\MANY{v}_l)) = \sig(t'(\MANY{v}_{l'}))$.
By Lemma~\ref{st:lem-key}, the two terms are in $\ST(D)$ and $\key(t'(\MANY{v}_l)) < \kappa$, so the pair is not a congruence pair, and $t'(\MANY{v}_l) \sim t'(\MANY{v}_{l'})$.
For $t' = r_{\mathrm{ax}}$ this is the lemma.
\end{proof}

\begin{lemma}[Safety]\label{st:lem-safe}
Assume $\Inv(\sigma)$.
If $(l, r)$ is an axiom pair of least key among the forced pairs, then $l \in \Hd$.
If $(u, u')$ is a congruence pair of least key among the forced pairs, then $u \in \Hd$ or $u' \in \Hd$.
\end{lemma}

\begin{proof}
Let $\kappa$ be the least key of a forced pair.
By Definition~\ref{st:def-key}, terms with the same signature have the same key.
Suppose that $(l, r)$ is an axiom pair of key $\kappa$ and $l \notin \Hd$, and let $l' := \src(l)$.
Then $l \in L$ and $r = \rhs(l)$ by Lemma~\ref{st:lem-set}(2).
By (I1), $\sig(l') = \sig(l)$ and $l \sim l' \sim \rhs(l')$, and $\rhs(l') \sim \rhs(l)$ by Lemma~\ref{st:lem-K}, so $l \sim \rhs(l)$, a contradiction.
Suppose that $(u, u')$ is a congruence pair of key $\kappa$ with $u, u' \notin \Hd$, and let $l := \src(u)$ and $l' := \src(u')$.
By (I1), $\sig(l) = \sig(u) = \sig(u') = \sig(l')$, so $\key(l) = \key(u) = \kappa$, and (I1) and Lemma~\ref{st:lem-K} give $u \sim l \sim \rhs(l) \sim \rhs(l') \sim l' \sim u'$, a contradiction.
\end{proof}

\subsection{Head forms and the invariant}\label{st:sec-inv}

The term DAG of a state has a node $\NF(\gamma)$ for each class $\gamma$, whose unfolding is the head form of $\gamma$ in the sense of Section~\ref{st:sec-idea}.
It is the head signature of $\gamma$ with each class replaced by its head form, and the node $\tn{u}$ is the signature of the term $u$ with each class replaced by its head form.
For $l \in L$ and a subterm $t'(\MANY{x})$ of the right-hand side of $\chi_l$, the node $\vartheta_l(t')$ stands for $t'(\MANY{x})$ with each argument variable replaced by the head form of the class of the corresponding member of $\MANY{v}_l$, so that $\tn{l}$ and $\vartheta_l(r_{\mathrm{ax}})$ stand for the two sides of an instance of $\chi_l$.

\begin{definition}[Head forms and the term DAG of a state]\label{st:def-nf}\label{s12:def-Tplus}
Let $\sigma$ be a state that satisfies (I3).
The nodes of the term DAG $\mathcal{A}_0$ are a node $\NF(\gamma)$, the \emph{head form} of $\gamma$, for each class $\gamma$, and a node $\tn{u}$ for each $u \in \ST(D)$, with the following labels and children, written with $\isnd$ of Definition~\ref{s12:def-dag}:
\begin{align*}
  \NF(\gamma) &\isnd g(\NF(\delta_1), \ldots, \NF(\delta_k)) && \text{if } \hd(\gamma) = (g, \delta_1, \ldots, \delta_k), \\
  \tn{u} &\isnd g(\NF(\delta_1), \ldots, \NF(\delta_k)) && \text{if } \sig(u) = (g, \delta_1, \ldots, \delta_k).
\end{align*}
Let $l \in L$, let $\chi_l$ be $l_{\mathrm{ax}}(\MANY{x}) = r_{\mathrm{ax}}(\MANY{x})$ with $\MANY{x} = x_1, \ldots, x_k$, and let $\MANY{v}_l = v_1, \ldots, v_k$ (Definition~\ref{st:def-rhs}).
Let $\vartheta_0(x_i) := \NF([v_i])$ for $i \le k$.
$\mathcal{A}(\sigma)$ results from $\mathcal{A}_0$ by the extensions by $\{r_{\mathrm{ax}}\}$ and $\vartheta_0$ (Definition~\ref{s12:def-subst}) for all $l \in L$, one after the other, and $\vartheta_l$ is the map $\vartheta$ of the extension for $l$.
For a list $\MANY{v} = v_1, \ldots, v_n$ of members of $\ST(D)$, $\NF([\MANY{v}])$ stands for the list $\NF([v_1]), \ldots, \NF([v_n])$.
\end{definition}

\begin{lemma}\label{st:lem-nf}
Assume $\Inv(\sigma)$.
\begin{enumerate}
\item $\mathcal{A}(\sigma)$ is a term DAG.
\item If $\gamma \to \delta$, then $\NF(\gamma) \succ \NF(\delta)$.
\item If $\sig(u) = \sig(w)$, then $\tn{u} \approx \tn{w}$.
\item If $u \in \Hd$, then $\tn{u} \approx \NF([u])$.
\item Let $l \in L$, in the notation of Definition~\ref{st:def-nf}.
  Then $\vartheta_l(x_i) = \NF([v_i])$, and $\vartheta_l(t') \isnd f'(\vartheta_l(t_1), \ldots, \vartheta_l(t_j))$ for every subterm $t' = f'(t_1, \ldots, t_j)$ of $r_{\mathrm{ax}}$.
\end{enumerate}
\end{lemma}

\begin{proof}
(1) By Lemma~\ref{s12:lem-ht}(1), the children of $\NF(\gamma)$ are nodes $\NF(\delta)$ with $\hgt(\delta) < \hgt(\gamma)$, and the children of the nodes $\tn{u}$ are head forms, so $\mathcal{A}_0$ is a term DAG.
The members of $\MANY{v}_l$ are subterms of $l$ and hence in $\ST(D)$, and Lemma~\ref{s12:lem-subst} applies to each extension.
(2) $\NF(\delta)$ is a child of $\NF(\gamma)$, so Lemma~\ref{s12:lem-lpo}(3) applies.
(3), (4) The two nodes have the same label and the same children, in (4) since $\sig(u) = \hd([u])$ for a head term $u$, so they are related by $\approx$ by its clause and Lemma~\ref{s12:lem-lpo}(1).
(5) holds by Definition~\ref{s12:def-subst}.
\end{proof}

\begin{lemma}[Axiom instances decrease]\label{st:lem-ax}\label{s12:lem-ax}
Assume $\Inv(\sigma)$.
For every $l \in L$, $\tn{l} \succ \vartheta_l(r_{\mathrm{ax}})$, where $r_{\mathrm{ax}}$ is the right-hand side of $\chi_l$ (Definitions~\ref{st:def-rhs} and~\ref{st:def-nf}).
\end{lemma}

\begin{proof}
Let $f$ be the outermost symbol of $l$.
We treat the three forms of $l$ in \eqref{eq:ax-forms}.
In each of them, $f' \sqsubset f$ for every function symbol $f' \ne f$ of $r_{\mathrm{ax}}$ by Lemma~\ref{st:lem-set}(1), and $\tn{l}$ is greater than its children and than their children by Lemma~\ref{s12:lem-lpo}(3).

\FormB.
The recursive call $f(x, \MANY{y})$ in $r_{\mathrm{ax}}$ has the same outermost symbol as $l$, and it is compared with $l$ by the first argument.
By (I2), $\beta d$ is a head term, so $\hd([\beta d]) = (\beta, [d])$.
With $p := \vartheta_l(f(x, \MANY{y}))$, Definition~\ref{st:def-nf} and Lemma~\ref{st:lem-nf}(5) give
\begin{align*}
  \tn{l} &\isnd f(\NF([\beta d]), \NF([\MANY{v}])), & \NF([\beta d]) &\isnd \beta(\NF([d])), \\
  p &\isnd f(\NF([d]), \NF([\MANY{v}])), & \vartheta_l(r_{\mathrm{ax}}) &\isnd h_\beta(\NF([d]), \NF([\MANY{v}]), p).
\end{align*}
Figure~\ref{fig:subst} shows these nodes in an example.
The nodes $\NF([v_i])$ are children of $\tn{l}$, and $\NF([d])$ is a child of the child $\NF([\beta d])$ of $\tn{l}$, so $\tn{l}$ is greater than every child of $p$.
The first children of $\tn{l}$ and of $p$ satisfy $\NF([\beta d]) \succ \NF([d])$, so (LPO3) with $i = 1$ gives $\tn{l} \succ p$.
Hence $\tn{l}$ is greater than every child of $\vartheta_l(r_{\mathrm{ax}})$, and $h_\beta \sqsubset f$, so (LPO2) gives $\tn{l} \succ \vartheta_l(r_{\mathrm{ax}})$.

\FormE.
Here $\vartheta_l(r_{\mathrm{ax}}) \isnd g(\NF([\MANY{v}]))$, the nodes $\NF([v_i])$ are children of $\tn{l}$, and $g \sqsubset f$, so (LPO2) applies.

\FormC.
Induction on the size of a subterm $t'$ of $r_{\mathrm{ax}}$ gives $\tn{l} \succ \vartheta_l(t')$:
for a variable $y_i$, $\vartheta_l(y_i) = \NF([v_i])$ is a child of $\tn{l}$, and for $t' = f'(t_1, \ldots, t_k)$, the induction hypothesis and $f' \sqsubset f$ give the claim by (LPO2).
\end{proof}

\begin{lemma}[Left-hand sides decrease]\label{st:lem-lhs}
Assume $\Inv(\sigma)$.
\begin{enumerate}
\item For every $l \in L$, $\tn{l} \succ \NF([\rhs(l)])$.
\item For every $u \in \ST(D) \setminus \Hd$, $\tn{u} \succ \NF([u])$.
\end{enumerate}
\end{lemma}

\begin{proof}
By Lemma~\ref{st:lem-ax}, $\tn{l}$ is greater than the node $\vartheta_l(r_{\mathrm{ax}})$.
The comparison of this node with the head form of the class of $\rhs(l)$ uses the lemma for the subterms of $\rhs(l)$, which have smaller keys.
We show the following for the keys $\kappa$ of members of $\ST(D)$, by induction on the number of members of $\ST(D)$ whose key is less than $\kappa$.
\begin{itemize}
\item[(a)] $\tn{l} \succ \NF([\rhs(l)])$ for every $l \in L$ with $\key(l) = \kappa$.
\item[(b)] $\tn{w} \succeq \NF([w])$ for every $w \in \ST(D)$ with $\key(w) = \kappa$.
\end{itemize}

(a) Let $l \in L$ have the key $\kappa$.
By Lemmas~\ref{st:lem-ax} and~\ref{s12:lem-lpo}(4), it suffices to show $\vartheta_l(r_{\mathrm{ax}}) \succeq \NF([\rhs(l)])$.

\FormB.
Let $w := f(d, \MANY{v})$, so that $\rhs(l) = h_\beta(d, \MANY{v}, w)$.
By Lemma~\ref{st:lem-key}, $w$ and $\rhs(l)$ are in $\ST(D)$ and have keys less than $\kappa$, so the induction hypothesis (b) gives $\tn{w} \succeq \NF([w])$ and $\tn{\rhs(l)} \succeq \NF([\rhs(l)])$.
With $p := \vartheta_l(f(x, \MANY{y}))$, Definition~\ref{st:def-nf} and Lemma~\ref{st:lem-nf}(5) give
\begin{align*}
  p &\isnd f(\NF([d]), \NF([\MANY{v}])), & \tn{w} &\isnd f(\NF([d]), \NF([\MANY{v}])), \\
  \vartheta_l(r_{\mathrm{ax}}) &\isnd h_\beta(\NF([d]), \NF([\MANY{v}]), p), & \tn{\rhs(l)} &\isnd h_\beta(\NF([d]), \NF([\MANY{v}]), \NF([w])).
\end{align*}
By the first line and Lemma~\ref{s12:lem-lpo}(6), (4), $p \succeq \tn{w} \succeq \NF([w])$.
So each child of $\vartheta_l(r_{\mathrm{ax}})$ is related by $\succeq$ to the corresponding child of $\tn{\rhs(l)}$, and Lemma~\ref{s12:lem-lpo}(6), (4) give
\[
  \vartheta_l(r_{\mathrm{ax}}) \succeq \tn{\rhs(l)} \succeq \NF([\rhs(l)]).
\]

\FormE.
Here $\rhs(l) = g(\MANY{v})$, and $\vartheta_l(r_{\mathrm{ax}})$ and $\tn{\rhs(l)}$ have the label $g$ and the children $\NF([\MANY{v}])$, so the last display holds in the same way.

\FormC.
Induction on the size of a subterm $t'(\MANY{y})$ of $r_{\mathrm{ax}}(\MANY{y})$ gives $\vartheta_l(t') \succeq \NF([t'(\MANY{v})])$.
For a variable the two nodes are the same.
For $t' = f'(t_1, \ldots, t_k)$ and $w := t'(\MANY{v})$, the induction hypothesis on $t'$ gives $\vartheta_l(t_i) \succeq \NF([t_i(\MANY{v})])$ for the children, and $\key(w) < \kappa$ by Lemma~\ref{st:lem-key}, so $\vartheta_l(t') \succeq \tn{w} \succeq \NF([w])$ as in the form \FormB.

(b) Let $w \in \ST(D)$ have the key $\kappa$.
If $w \in \Hd$, then $\tn{w} \approx \NF([w])$ by Lemma~\ref{st:lem-nf}(4).
If $w \notin \Hd$, let $l := \src(w)$.
By (I1), $\sig(l) = \sig(w)$ and $[\rhs(l)] = [l] = [w]$.
So $\key(l) = \kappa$ by Definition~\ref{st:def-key}, and $\tn{l} \approx \tn{w}$ by Lemma~\ref{st:lem-nf}(3).
Then (a) and Lemma~\ref{s12:lem-lpo}(2) give $\tn{w} \succ \NF([\rhs(l)]) = \NF([w])$, which is also the second assertion of the lemma.
\end{proof}

\begin{lemma}[A step preserves $\Inv$]\label{st:lem-step}
Assume $\Inv(\sigma)$ and that $\sigma$ has a forced pair.
Then $\Step(\sigma)$ satisfies $\Inv$ and has one class fewer than $\sigma$.
\end{lemma}

\begin{proof}
Let $\sigma = ({\sim}, \hd, \src)$ with the set $\Hd$ of head terms, let $\Step(\sigma) = ({\sim'}, \hd', \src')$, and let $P$, $\Rem$, $\Kept$, $l^\ast$, $Z$ and $\varphi$ be as in Definition~\ref{st:def-step}.
The classes, signatures, head terms and edges of $\Step(\sigma)$ are written $[u]'$, $\sig'(u)$, $\Hd'$ and $\gamma \to' \delta$.
The classes of $\sim'$ are $Z$ and the classes of $\sim$ other than $\Rem$ and $\Kept$, and $\Rem \ne \Kept$, so the number of classes decreases by one.
The merge makes the classes coarser and leaves the outermost symbols unchanged, that is, $[u]' = \varphi([u])$ for every $u$ and
\[
  \sig'(u) = \varphi(\sig(u)) = (g, \varphi([s_1]), \ldots, \varphi([s_k])) \qquad \text{for } u = g(s_1, \ldots, s_k) \in \ST(D).
\]
So $\sig(u) = \sig(w)$ implies $\sig'(u) = \sig'(w)$.
By Lemmas~\ref{st:lem-set}(2) and~\ref{st:lem-safe}, $r = \rhs(l)$ and $l \in \Hd$ in the case (M1), and both members of $P$ are head terms in the case (M3), so that $\hd(\Rem) = \sig(u') = \sig(u) = \hd(\Kept)$ in this case.
We show that every $w \in \Hd \setminus \Hd'$ is in $\Rem$ and that the case is then (M1) or (M2).
If $w \in \Hd$ and $[w] \ne \Rem$, then $\sig'(w) = \varphi(\hd([w])) = \hd'([w]')$, so $w \in \Hd'$.
In the case (M3) the same holds for $w \in \Hd \cap \Rem$, since $\varphi(\hd(\Rem)) = \varphi(\hd(\Kept)) = \hd'(Z)$.

\emph{(I1) and (I2).}
Let $w \notin \Hd'$.
If $w \notin \Hd$, then $w$ has the source $\src'(w) = \src(w)$, and the conditions of (I1) remain true, since $\sim \subseteq \sim'$ and equal signatures remain equal.
Let $w \in \Hd$, so that $w \in \Rem$, the case is (M1) or (M2), $\src'(w) = l^\ast$, and $\sig(w) = \hd(\Rem)$.
In the case (M1), $l^\ast = l$ is in $\Rem$ and in $\Hd$, so $\sig(l^\ast) = \hd(\Rem)$, and $\rhs(l^\ast) \in \Kept$.
In the case (M2), (I1) for $u'$ gives $l^\ast = \src(u') \in \Kept$, $\sig(l^\ast) = \sig(u') = \sig(u) = \hd(\Rem)$, and $l^\ast \sim \rhs(l^\ast)$.
In both cases $l^\ast \sim' w$, $\sig'(l^\ast) = \sig'(w)$ and $l^\ast \sim' \rhs(l^\ast)$, which is (I1) for $w$.
Moreover the outermost symbol of $w$ is that of $l^\ast \in L$, which is outside $\Basis$ by \eqref{eq:inst}.
So a term whose outermost symbol is in $\Basis$, which is in $\Hd$ by (I2) for $\sigma$, is in $\Hd'$, and (I2) holds.

\emph{Edges.}
By the definition of $\hd'$, the edges of $\Step(\sigma)$ are the edges $\varphi(\gamma) \to' \varphi(\delta)$ for the edges $\gamma \to \delta$ of $\sigma$ with $\gamma \ne \Rem$.
Hence, by Lemma~\ref{s12:lem-ht}(3), (I3) holds for $\Step(\sigma)$ if a map $m$ from the classes of $\sigma$ to the numbers below $K$ satisfies
\begin{equation}\label{eq:step-m}
  m(\Rem) = m(\Kept), \qquad m(\gamma) > m(\delta) \text{ for every edge } \gamma \to \delta \text{ of } \sigma \text{ with } \gamma \ne \Rem,
\end{equation}
since then $\mu(\varphi(\gamma)) := m(\gamma)$ defines a map $\mu$ on the classes of $\Step(\sigma)$ that decreases along its edges.

\emph{(I3) in the cases (M1) and (M2).}
The edges out of $Z$ are the images of the edges out of $\Kept$, and the edges into $Z$ are the images of the edges into $\Kept$ and into $\Rem$.
The heights of $\sigma$, with the value $\hgt(\Kept)$ at $\Rem$, decrease along the former, but $\hgt(\gamma) \le \hgt(\Kept)$ is possible for an edge $\gamma \to \Rem$.
The map $m$ therefore adds a number $M$ above all heights to the classes whose head form is at least that of $\Rem$.
We first show
\begin{equation}\label{eq:step-hf}
  \NF(\Rem) \succ \NF(\Kept).
\end{equation}
In the case (M1), $l \in \Hd$, and Lemmas~\ref{st:lem-nf}(4) and~\ref{st:lem-lhs}(1) give $\NF(\Rem) \approx \tn{l} \succ \NF([\rhs(l)]) = \NF(\Kept)$.
In the case (M2), $u \in \Hd$, $u' \notin \Hd$ and $\sig(u) = \sig(u')$, and Lemmas~\ref{st:lem-nf}(4), (3) and~\ref{st:lem-lhs}(2) give $\NF(\Rem) \approx \tn{u} \approx \tn{u'} \succ \NF([u']) = \NF(\Kept)$.
In both cases Lemma~\ref{s12:lem-lpo}(2) gives \eqref{eq:step-hf}.

Let $M := 1 + \max_\gamma \hgt(\gamma)$, and let
\[
  m(\gamma) :=
  \begin{cases}
    \hgt(\Kept) & \text{if } \gamma \in \{\Rem, \Kept\}, \\
    \hgt(\gamma) + M & \text{if } \gamma \notin \{\Rem, \Kept\} \text{ and } \NF(\gamma) \succeq \NF(\Rem), \\
    \hgt(\gamma) & \text{otherwise.}
  \end{cases}
\]
By Lemma~\ref{s12:lem-ht}(2), $M \le \#\ST(D)$, so $m(\gamma) < 2M \le K$.
Let $\gamma \to \delta$ be an edge of $\sigma$ with $\gamma \ne \Rem$.
By Lemmas~\ref{s12:lem-ht}(1) and~\ref{st:lem-nf}(2), $\hgt(\gamma) > \hgt(\delta)$ and $\NF(\gamma) \succ \NF(\delta)$.

(i) $\gamma = \Kept$.
By \eqref{eq:step-hf}, $\NF(\Rem) \succ \NF(\Kept) \succ \NF(\delta)$.
So $\delta \ne \Kept$, $\delta \ne \Rem$ and $\NF(\delta) \not\succeq \NF(\Rem)$ by Lemma~\ref{s12:lem-lpo}(4), (5).
(ii) $\gamma \ne \Kept$ and $\delta = \Rem$.
Then $\NF(\gamma) \succ \NF(\Rem)$.
In these two cases the definition of $m$ gives
\begin{align*}
  \text{(i)} \quad & m(\Kept) = \hgt(\Kept) > \hgt(\delta) = m(\delta), \\
  \text{(ii)} \quad & m(\gamma) = \hgt(\gamma) + M \ge M > \hgt(\Kept) = m(\Rem).
\end{align*}

(iii) $\gamma \ne \Kept$ and $\delta \ne \Rem$.
If $\delta \ne \Kept$ and $\NF(\delta) \succeq \NF(\Rem)$, then $\NF(\gamma) \succeq \NF(\Rem)$ by Lemma~\ref{s12:lem-lpo}(4), so $m(\gamma) = \hgt(\gamma) + M > \hgt(\delta) + M = m(\delta)$.
Otherwise $m(\delta) = \hgt(\delta)$, and $m(\gamma) \ge \hgt(\gamma) > \hgt(\delta) = m(\delta)$.

\emph{(I3) in the case (M3).}
Since $\hd(\Rem) = \hd(\Kept)$, the classes $\Rem$ and $\Kept$ have the same edges out of them in $\sigma$, and hence $\hgt(\Rem) = \hgt(\Kept)$.
So $m := \hgt$ satisfies \eqref{eq:step-m} by Lemma~\ref{s12:lem-ht}(1), and its values are below $K$ by Lemma~\ref{s12:lem-ht}(2).
\end{proof}

\begin{theorem}\label{st:thm}\label{s12:thm}
$\Sot$ proves the following, for every DAG-like derivation $D$ of \PET and the relation $\simeq_D$ of Definition~\ref{st:def-step}.
\begin{enumerate}
\item[(T1)] $\simeq_D$ is a congruence on $\ST(D)$, and $l \simeq_D \rhs(l)$ for every $l \in L$.
\item[(T2)] If $\beta s \simeq_D \beta' s'$ with $\beta, \beta' \in \{0, 1\}$, then $\beta = \beta'$ and $s \simeq_D s'$; and $\EmpSeq \simeq_D \beta s$ does not hold.
\item[(T3)] $t \simeq_D u$ for every equation $t = u$ of $D$.
\item[(T4)] If $c$ and $c'$ are distinct closed terms over $\Basis$, then the conclusion of $D$ is not $c = c'$.
\end{enumerate}
In particular, $\Sot \vdash \PET \ndag c = c'$ for distinct closed terms $c$, $c'$ over $\Basis$, and $\Sot \vdash \DCon(\PET)$.
\end{theorem}

\begin{proof}
We argue in $\Sot$.
In $\sigma_0$ the classes are the sets $\{u\}$ for $u \in \ST(D)$, and every term is a head term, so (I1) and (I2) hold.
There is an edge $\{u\} \to \{s\}$ only if $s$ is an argument of $u$, so the number of the members of $\ST(D)$ that are proper subterms of $u$ is below $\#\ST(D)$ and decreases along the edges, and (I3) holds by Lemma~\ref{s12:lem-ht}(3).
By Lemma~\ref{st:lem-step} and induction on $t$, for every $t \le \#\ST(D)$, $\Inv(\sigma_t)$ holds, and $\sigma_t$ has at most $\#\ST(D) - t$ classes or $\sigma_{t'}$ has no forced pair for some $t' < t$.
Every state has a class, so $\sigma_{t'}$ has no forced pair for some $t' < \#\ST(D)$, and $\sigma_{\#\ST(D)} = \sigma_{t'}$ by Definition~\ref{st:def-step} and induction.
Hence $\sigma_{\#\ST(D)}$ satisfies $\Inv$ and has no forced pair.

(T1) Two terms $g(s_1, \ldots, s_k), g(s'_1, \ldots, s'_k) \in \ST(D)$ with $s_i \simeq_D s'_i$ for every $i$ have the same signature, and there is no congruence pair, so they are in the same class.
For $l \in L$, $l = \rhs(l)$ is the equation at an \RAx node by Lemma~\ref{st:lem-set}(2), and there is no axiom pair, so $l \simeq_D \rhs(l)$.
(T2) is Lemma~\ref{st:lem-cons}.
(T3) We show $t \simeq_D u$ for the equation $t = u$ of every node of $D$, by induction on the height of the node.
At an \RAx node the equation is $l = \rhs(l)$ by Lemma~\ref{st:lem-set}(2), and (T1) applies.
At a node of another rule of~\eqref{eq:dag-rules}, the claim follows from the induction hypothesis for the premises, since $\simeq_D$ is an equivalence relation and, by (T1), a congruence on $\ST(D)$.
(T4) By (T2) and induction on $n$, $c \simeq_D c'$ implies $c = c'$ for all closed terms $c$, $c'$ over $\Basis$ in $\ST(D)$ such that $c$ has size at most $n$.
If the conclusion of $D$ is $c = c'$ with closed terms $c$, $c'$ over $\Basis$, then $c \simeq_D c'$ by (T3), and hence $c = c'$.
By~\eqref{eq:dprf}--\eqref{eq:dcon-pet}, (T4) gives the last two assertions.
\end{proof}

\section{\TRD and \TRDS: propositional logic over equations}\label{sec:trd}

$\TRD(\Ax)$ is classical propositional logic with equations as atoms, formulated as a sequent calculus whose initial sequents are the rules of $\PET(\Ax)$.
$\TRDS(\Ax)$ adds a rule that substitutes terms for variables in a whole sequent.

\subsection{Rules, derivations and consistency}\label{sec:con}

\begin{definition}[Formulas and sequents]\label{def:formula}
\emph{Formulas} are built from open or closed equations by $\neg$, $\land$, $\lor$ and $\entails$, and are denoted $\psi, \xi$.
The \emph{size} of a formula is the number of occurrences of equations and connectives in it.
A \emph{sequent} is $\Gamma \implies \Delta$ with $\Gamma$ and $\Delta$ finite multisets of formulas.
The \emph{terms} of a formula or of a sequent are the sides of the equations that occur in it.
For a formula or sequent $\psi$, $\psi[\MANY{u}/\MANY{x}]$ is $\psi$ with the substitution $[\MANY{u}/\MANY{x}]$ applied to each of its terms.
A \emph{closing map} is a map $\rho$ from a finite set of variables $x_1, \ldots, x_n$ to closed terms.
For a term, formula or sequent $\psi$ whose variables are among $x_1, \ldots, x_n$, $\clm{\psi}{\rho}$ is $\psi[\rho(x_1), \ldots, \rho(x_n)/x_1, \ldots, x_n]$.
\end{definition}

\begin{definition}[\TRD and \TRDS]\label{def:trd}\label{sb:def-trds}
The initial sequents of $\TRD(\Ax)$ are $\psi \implies \psi$ (\RId) and the following, where $e$ is an open or closed equation with $\Inst(e)$, $f$ is a function symbol, $n = \ar(f)$, and $t$, $u$, $v$, and $t_q$ and $u_q$ for $q \le n$ are terms.
\begin{align*}
  \RAx:\ & {} \implies e, & \RRe:\ & {} \implies t = t, & \RSy:\ & t = u \implies u = t, \\
  \RTr:\ & t = v,\ v = u \implies t = u,
\end{align*}
\[
  \RCo:\ t_1 = u_1, \ldots, t_n = u_n \implies f(t_1, \ldots, t_n) = f(u_1, \ldots, u_n).
\]
The inference rules of $\TRD(\Ax)$ are those of the classical sequent calculus for sequents of multisets, namely weakening and contraction on both sides, \RCut, and the left and right rules for $\neg$, $\land$, $\lor$ and $\entails$.
$\TRDS(\Ax)$ has the rules of $\TRD(\Ax)$ and the rule \RSub, which derives $\Gamma[\MANY{v}/\MANY{x}] \implies \Delta[\MANY{v}/\MANY{x}]$ from $\Gamma \implies \Delta$ for a list $\MANY{x}$ of distinct variables and a list $\MANY{v}$ of terms of the same length.
\end{definition}

\begin{definition}[Derivations, proofs and consistency]\label{def:trd-code}\label{def:trd-con}
\emph{DAG-like} and \emph{tree-like derivations} $\pi$ of \TRDS, their roots, the heights of their nodes and their \RAx nodes, \RSub nodes and so on are defined as in Definition~\ref{def:dag}, with the rules of \TRDS and with sequents in place of equations.
Each node $\alpha$ of $\pi$ has a rule $r_\alpha$, a sequent $\Gamma_\alpha \implies \Delta_\alpha$ and a sequence of premises, whose sequents form with $\Gamma_\alpha \implies \Delta_\alpha$ an instance of $r_\alpha$.
An \RSub node $\alpha$ has in addition the lists $\MANY{x}_\alpha$ and $\MANY{v}_\alpha$ of this instance.
The \emph{terms of $\alpha$} are the terms of the sequent of $\alpha$, and the \emph{terms of $\pi$} are the terms of its nodes.
A derivation of \TRD is a derivation of \TRDS without \RSub nodes.
In a tree-like derivation, the \emph{parent} of a node $\alpha$ other than the root is the node of which $\alpha$ is a premise.
The \emph{depth} of the root is $0$, and the depth of every other node is $1$ plus the depth of its parent.
The \emph{path} from $\alpha$ to the root consists of $\alpha$, its parent, and so on up to the root.
For an equation $e_0$, the predicates $\Prf(\pi, e_0)$, $\DPrfT(\pi, e_0)$ and $\PrfS(\pi, e_0)$ state that the sequent of the root of $\pi$ is ${} \implies e_0$ and that $\pi$ is a tree-like derivation of \TRD, a DAG-like derivation of \TRD, and a tree-like derivation of \TRDS, respectively.
Such a derivation $\pi$ is a tree-like or DAG-like \emph{proof} of $e_0$.
Let
\begin{align*}
  \TRD \ntree e_0 &:\iff \forall \pi\ \neg \Prf(\pi, e_0), \qquad \TRD \ndag e_0 :\iff \forall \pi\ \neg \DPrfT(\pi, e_0), \\
  \TRDS \ntree e_0 &:\iff \forall \pi\ \neg \PrfS(\pi, e_0).
\end{align*}
$\Con(\TRD)$, $\DCon(\TRD)$ and $\Con(\TRDS)$ are these three statements for the equation $0\EmpSeq = 1\EmpSeq$ as $e_0$.
\end{definition}

\subsection{Constants for the nodes of term DAGs}\label{sec:trds-const}

Section~\ref{sec:trds-truth} gives the terms that the substitutions of a tree-like derivation of \TRDS compose to by nodes of a term DAG.
To apply Theorem~\ref{s12:thm}, it names each node $p$ by a new constant, with an axiom which states that the constant is equal to the label of $p$ applied to the constants of the children of $p$.
The following definition does this for all term DAGs with labels in $\mathcal{F}$, so that Section~\ref{sec:dcon} applies to one extended set of symbols.

\begin{definition}[Constants for the nodes of term DAGs]\label{sb:def-axp}
$\Fp$ consists of the members of $\mathcal{F}$ and of a new function symbol $\kk_{\Tg,p}$ of arity $0$ for every term DAG $\Tg$ with labels in $\mathcal{F}$ (Definition~\ref{s12:def-dag}) and every node $p$ of $\Tg$.
For a node $p \isnd g(q_1, \ldots, q_n)$ of $\Tg$, the \emph{defining equation} of $\kk_{\Tg,p}$ is
\begin{equation}\label{sb:eq-kdef}
  \kk_{\Tg,p} = g(\kk_{\Tg,q_1}, \ldots, \kk_{\Tg,q_n}).
\end{equation}
$\Defsp(\kk_{\Tg,p})$ is the list with this one equation, and $\Defsp(f) := \Defs(f)$ for $f \in \mathcal{F} \setminus \Basis$.
$\Axp := \bigcup_{f \in \Fp \setminus \Basis} \Defsp(f)$, and $\InstP$ is defined from $\Defsp$ by \eqref{eq:inst}.
$\PET(\Axp)$ is \PET with $\Fp$, $\Defsp$ and $\InstP$ in place of $\mathcal{F}$, $\Defs$ and $\Inst$.
\end{definition}

A defining equation contains, besides a label, only the constants of the children of the node, and the relation ``is a child of'' has no cycle.
So the constants can be given indices under which the extended axioms are well-founded (Lemma~\ref{sb:lem-axp}).

\subsection{Assumptions on codes}\label{sec:trd-codes}

\begin{assumption}\label{sb:ass-codes}
The natural coding of formulas, sequents, derivations of \TRDS and term DAGs as strings over a finite alphabet, with every symbol written by its index, has the properties (A4) and (A5) below.
With suitable indices of the constants, the natural coding over $\Fp$ has the properties (A6).
We fix such a coding and such indices.
\begin{enumerate}
\item[(A4)] Formulas, sequents, derivations of \TRDS and term DAGs with labels in $\mathcal{F}$ are coded by binary strings.
  The components of a formula are its outermost connective and its immediate subformulas, and those of a sequent the members of its two multisets.
  Those of a node of a derivation are its rule, its sequent, its premises and the lists of an \RSub node, and those of a node of a term DAG its label and its children.
  The set of the objects of each kind, their nodes, roots and components, the height of a node, the depth of a node of a tree-like derivation, and the substitution $\psi[\MANY{u}/\MANY{x}]$ on formulas and sequents are polynomial-time in the codes.
  For each kind of object, the map that forms an object from its components is polynomial-time, and $\Sot$ proves that this map and the map that takes the components of an object are inverse to each other.
  $\Sot$ also proves the clauses that define the height, the depth and the substitution, by which the substitution commutes with the connectives and with the formation of equations and of sequents.
\item[(A5)] The \emph{length} $\mathbf{l}(O)$ of a formula, sequent, derivation of \TRDS or term DAG $O$ is the sum of the lengths of the terms and labels that occur in $O$, including the members of the lists of the \RSub nodes, and of the numbers of the equations, connectives, nodes, premises and children of $O$.
  These objects satisfy $\mathbf{l}(O) \le |O|$, and $|O|$ is bounded by a polynomial in $\mathbf{l}(O)$ for them and for the derivations of \PET.
\item[(A6)] The symbols of $\Fp$ have indices with the following properties, which $\Sot$ proves.
  The members of $\mathcal{F}$ are ordered by their indices in $\Fp$ as by their indices in $\mathcal{F}$, and the index of a member of $\mathcal{F}$ in $\Fp$ is at most one digit longer than its index in $\mathcal{F}$.
  The index of $\kk_{\Tg,p}$ is greater than the indices of the other symbols outside $\Basis$ in the defining equation of $\kk_{\Tg,p}$, and the length of this index is bounded by a polynomial in $\mathbf{l}(\Tg)$.
  Moreover, membership in $\mathcal{F}$ is polynomial-time on $\Fp$, the index of a member of $\mathcal{F}$ in $\Fp$ and its index in $\mathcal{F}$ are polynomial-time functions of each other, $\Tg$ and $p$ are polynomial-time functions of $\kk_{\Tg,p}$, $\kk_{\Tg,p}$ is a polynomial-time function of $\Tg$ and $p$, and the conditions of (A0), (A3) and (A5) on codes hold with $\Fp$ in place of $\mathcal{F}$.
\end{enumerate}
(A4)--(A6) hold in the rest of the paper.
\end{assumption}

The three proof predicates of Definition~\ref{def:trd-con} are then polynomial-time, and its three statements are $\forall\Pi^b_1$ sentences.

\begin{lemma}\label{sb:lem-axp}
$\Fp$, $\Axp$ and $\Defsp$ satisfy (A0)--(A3) in place of $\mathcal{F}$, $\Ax$ and $\Defs$.
\end{lemma}

\begin{proof}
The conditions of (A0) and (A3) on codes are assumed for $\Fp$.
$\Defsp$ is polynomial-time, since membership in $\mathcal{F}$ is polynomial-time on $\Fp$, the indices of a member of $\mathcal{F}$ in $\Fp$ and in $\mathcal{F}$ are polynomial-time functions of each other, and $\Tg$ and $p$ are polynomial-time functions of $\kk_{\Tg,p}$, so it is a presentation of $\Axp$.
We show $\NiceWF(f, \Defsp(f))$ in $\Sot$.
For $f \in \mathcal{F} \setminus \Basis$, it holds since $\Defsp(f) = \Defs(f)$ and the members of $\mathcal{F}$ keep the order of their indices.
Let $p \isnd g(q_1, \ldots, q_n)$ be a node of $\Tg$.
The relation ``is a child of'' has no cycle, so $p$ is none of $q_1, \ldots, q_n$, and $\kk_{\Tg,p}$ does not occur in the right-hand side of \eqref{sb:eq-kdef}.
So \eqref{sb:eq-kdef} has the form \eqref{eq:nice-comp} for a symbol of arity $0$.
The index of $\kk_{\Tg,p}$ is greater than the indices of the symbols outside $\Basis$ of this right-hand side, which gives $\NiceWF(\kk_{\Tg,p}, \Defsp(\kk_{\Tg,p}))$.
\end{proof}

\section{The consistency of \TRD and \TRDS in $S^1_2$}\label{sec:trds}

Both proofs of this section use closing maps under which the axiom instances of the given derivation $\pi$ become axiom instances of a DAG-like derivation of \PET, and every sequent of $\pi$ is true under the congruence of Theorem~\ref{s12:thm} for that derivation.
A DAG-like derivation of \TRD has one closing map for all its nodes, and a tree-like derivation of \TRDS has one for each node.

\subsection{DAG-like proofs of \TRD}\label{sec:trd-dag}

\begin{definition}[Truth]\label{sb:def-truth}
Let $\equiv$ be an equivalence relation on a finite set $T$ of closed terms, and let $\rho$ be a closing map (Definition~\ref{def:formula}).
\emph{Truth under $\equiv$ and $\rho$} is defined for the formulas and sequents all of whose terms $t$ satisfy $\clm{t}{\rho} \in T$, by recursion on the size.
For equations and sequents,
\begin{align*}
  (\equiv, \rho) \models t = u &:\iff \clm{t}{\rho} \equiv \clm{u}{\rho}, \\
  (\equiv, \rho) \models \Gamma \implies \Delta &:\iff (\equiv, \rho) \not\models \psi \text{ for some } \psi \in \Gamma, \text{ or } (\equiv, \rho) \models \psi \text{ for some } \psi \in \Delta,
\end{align*}
and the connectives $\neg$, $\land$, $\lor$ and $\entails$ have their classical truth tables.
A formula or sequent $\psi$ is \emph{true} under $\equiv$ and $\rho$ if $(\equiv, \rho) \models \psi$, and \emph{false} otherwise.
\end{definition}

\begin{lemma}[$\Sot$]\label{sb:lem-pet}
Let $\equiv$, $T$ and $\rho$ be as in Definition~\ref{sb:def-truth}.
\begin{enumerate}
\item If an open or closed equation $t = u$ satisfies $\Inst$ and the domain of $\rho$ contains its variables, then $\clm{t}{\rho} = \clm{u}{\rho}$ satisfies $\Inst$.
\item Let $D$ be a DAG-like derivation of \PET, and let $\simeq_D$ be as in Definition~\ref{st:def-step}.
  If $c \simeq_D c'$ for closed terms $c$, $c'$ over $\Basis$ in $\ST(D)$, then $c$ and $c'$ are the same term.
\item Let $\equiv$ be a congruence on $T$, and let an instance of a rule of \TRD other than \RAx satisfy $\clm{t}{\rho} \in T$ for every term $t$ of its premises and of its conclusion.
  If the premises are true under $\equiv$ and $\rho$, then so is the conclusion.
\end{enumerate}
\end{lemma}

\begin{proof}
(1) Let $f$ be the outermost symbol of $t$.
By \eqref{eq:inst}, $t = u$ is an instance of a member of $\Defs(f)$, which has one of the forms of Definition~\ref{def:nice}.
So there are a member $l_{\mathrm{ax}}(\MANY{x}) = r_{\mathrm{ax}}(\MANY{x})$ of $\Defs(f)$, written with its argument variables (Definition~\ref{def:nice}), and a list $\MANY{v} = v_1, \ldots, v_n$ of terms such that $t$ is $l_{\mathrm{ax}}(\MANY{v})$ and $u$ is $r_{\mathrm{ax}}(\MANY{v})$.
Then $\clm{t}{\rho}$ is $l_{\mathrm{ax}}(\clm{v_1}{\rho}, \ldots, \clm{v_n}{\rho})$ and $\clm{u}{\rho}$ is $r_{\mathrm{ax}}(\clm{v_1}{\rho}, \ldots, \clm{v_n}{\rho})$, the two sides of an instance of the same member.

(2) follows from Theorem~\ref{s12:thm}~(T2) by induction on the size of $c$, as in the proof of (T4).

(3) For \RCo, the truth of the formulas on the left of the initial sequent gives $\clm{t_q}{\rho} \equiv \clm{u_q}{\rho}$ for every $q \le n$, with $n$ as in Definition~\ref{def:trd}, and the congruence property gives $\clm{f(t_1, \ldots, t_n)}{\rho} \equiv \clm{f(u_1, \ldots, u_n)}{\rho}$.
For \RRe, \RSy and \RTr the claim holds since $\equiv$ is an equivalence relation, and for the other rules by the soundness of classical propositional logic.
\end{proof}

A derivation of \TRD has no \RSub nodes, so its nodes remain instances of their rules when every variable is replaced by $\EmpSeq$.
The nodes (E2) of the following definition put the terms that result into the domain of the congruence of Theorem~\ref{s12:thm}.

\begin{definition}[$\Deps(\pi)$]\label{sb:def-Deps}
Let $\pi$ be a DAG-like derivation of \TRD.
$\rhoeps$ is the closing map with $\rhoeps(x) := \EmpSeq$ for every variable $x$ that occurs in a sequent of $\pi$, and $\epscl{\psi}$ stands for $\clm{\psi}{\rhoeps}$.
$\Deps(\pi)$ consists of the following nodes, each with a rule and an equation and without premises, and a fixed one of them is its root:
\begin{itemize}
\item[(E1)] a node with the rule \RAx and the equation $\epscl{t} = \epscl{u}$ for every \RAx node of $\pi$, where ${} \implies t = u$ is the sequent of that node;
\item[(E2)] a node with the rule \RRe and the equation $\epscl{t} = \epscl{t}$ for every term $t$ of $\pi$.
\end{itemize}
\end{definition}

\begin{proposition}[$\Sot$]\label{sb:prop-sound-eps}
Let $\pi$ be a DAG-like derivation of \TRD.
\begin{enumerate}
\item $\Deps(\pi)$ is a DAG-like derivation of \PET.
\item Let $\simeps$ be the relation $\simeq_{\Deps(\pi)}$ of Definition~\ref{st:def-step} on $\ST(\Deps(\pi))$.
  Then $(\simeps, \rhoeps) \models \Gamma_\alpha \implies \Delta_\alpha$ for every node $\alpha$ of $\pi$.
\end{enumerate}
\end{proposition}

\begin{proof}
(1) The equations of (E1) satisfy $\Inst$ by Lemma~\ref{sb:lem-pet}(1), and those of (E2) have the form $t = t$.
A node of least height of $\pi$ has no premises, and its initial sequent has a term, so $\Deps(\pi)$ has a node.

(2) By (1) and Theorem~\ref{s12:thm} (T1), (T3), $\simeps$ is a congruence on $\ST(\Deps(\pi))$ that relates the two sides of every equation of (E1).
We show the claim by induction on the height of $\alpha$.
If $\alpha$ is an \RAx node, then its sequent is ${} \implies t = u$, and $\epscl{t} \simeps \epscl{u}$.
Otherwise Lemma~\ref{sb:lem-pet}(3) applies to $\simeps$ and $\rhoeps$, since $\epscl{t} \in \ST(\Deps(\pi))$ for every term $t$ of $\pi$ by (E2).
\end{proof}

\begin{theorem}\label{sb:thm-dag}
$\Sot$ proves that, for every DAG-like derivation $\pi$ of \TRD and all distinct closed terms $c$, $c'$ over $\Basis$, the sequent of the root of $\pi$ is not ${} \implies c = c'$.
In particular, $S^1_2 \vdash \TRD \ndag c = c'$ and $S^1_2 \vdash \TRD \ntree c = c'$ for distinct closed terms $c$, $c'$ over $\Basis$, and $S^1_2$ proves $\DCon(\TRD)$ and $\Con(\TRD)$.
\end{theorem}

\begin{proof}
Suppose $\DPrfT(\pi, c = c')$ for closed terms $c$, $c'$ over $\Basis$.
By Proposition~\ref{sb:prop-sound-eps}(2) for the root of $\pi$, $\epscl{c} \simeps \epscl{c'}$ for the relation $\simeps$ of that proposition.
The terms $c$ and $c'$ are closed, so $\epscl{c}$ is $c$ and $\epscl{c'}$ is $c'$, and both are in $\ST(\Deps(\pi))$ by (E2).
By Proposition~\ref{sb:prop-sound-eps}(1) and Lemma~\ref{sb:lem-pet}(2) for $\Deps(\pi)$, $c$ and $c'$ are the same term.
The assertions on tree-like proofs follow, since $\Prf(\pi, c = c')$ implies $\DPrfT(\pi, c = c')$.
\end{proof}

\subsection{Tree-like proofs of \TRDS}\label{sec:trds-truth}

In a tree-like derivation $\pi$ of \TRDS, every node $\alpha$ has exactly one path to the root.
The substitutions of the \RSub nodes on this path therefore compose to one substitution for $\alpha$.
With the composed substitution of each node applied to its sequent, an \RSub node and its premise have the same sequent, and the argument of Section~\ref{sec:trd-dag} applies.
Repeated substitutions, however, make the composed terms exponentially long in the length of $\pi$ (Example~\ref{sb:ex-env}).
As a term DAG, the composed terms are small.
A composed term arises from a term of an \RSub node when the variables of that term are replaced by composed terms.
So one node for each occurrence of a function symbol in the \RSub nodes of $\pi$ suffices, with the nodes for the variables as children (Definition~\ref{sb:def-env}, Lemma~\ref{sb:lem-env}).
We name each node $p$ of this term DAG by a new constant, whose defining equation equates it with the label of $p$ applied to the constants of the children of $p$ (Definition~\ref{sb:def-axp}).
The axiom instances of $\pi$, with the constants in place of the variables, and the defining equations form a DAG-like derivation of \PET over the extended axioms (Definition~\ref{sb:def-D}), and Theorem~\ref{s12:thm} applies to it.
In a DAG-like derivation of \TRDS, a node can be a premise of several nodes.
Its paths to the root then give several composed substitutions, where the construction requires one.

In the following definition, the node $\eta_\alpha(x)$ stands for the term that the \RSub nodes on the path from $\alpha$ to the root put in the place of $x$, with $\EmpSeq$ for the variables that remain, and $\vartheta_\alpha(w)$ for the term $w$ of an \RSub node $\alpha$ with its variables replaced in this way.

\begin{definition}[$\Tg(\pi)$, $\eta_\alpha$ and $\vartheta_\alpha$]\label{sb:def-env}
Throughout this subsection, $\pi$ is a tree-like derivation of \TRDS, and $Y$ is the set of the variables that occur in the sequents of $\pi$ or in the lists of its \RSub nodes.
For an \RSub node $\alpha$, the members of $\MANY{x}_\alpha$ and $\MANY{v}_\alpha$ are $x_{\alpha,1}, x_{\alpha,2}, \ldots$ and $v_{\alpha,1}, v_{\alpha,2}, \ldots$, and $R_\alpha$ is the set of the non-variable subterms of the members of $\MANY{v}_\alpha$.
$\Tg(\pi)$ consists of a node $\pe$ and of one node $\vartheta_\alpha(w)$ for each pair of an \RSub node $\alpha$ of $\pi$ and a member $w$ of $R_\alpha$.
The labels and children of these nodes are given together with a map $\eta_\alpha$ from $Y$ to the nodes of $\Tg(\pi)$ for each node $\alpha$ of $\pi$, by recursion on the depth of $\alpha$, as follows.
\begin{itemize}
\item $\pe \isnd \EmpSeq$, and if $\alpha$ is the root, then $\eta_\alpha(y) := \pe$ for every $y \in Y$.
\item If the parent $\alpha'$ of $\alpha$ is not an \RSub node, then $\eta_\alpha := \eta_{\alpha'}$.
\item If the parent $\alpha'$ of $\alpha$ is an \RSub node, then $\eta_\alpha(x_{\alpha',q}) := \vartheta_{\alpha'}(v_{\alpha',q})$ for every $q$, and $\eta_\alpha(y) := \eta_{\alpha'}(y)$ for the other $y \in Y$.
\item If $\alpha$ is an \RSub node, then $\vartheta_\alpha(y) := \eta_\alpha(y)$ for every $y \in Y$, and for every $w = g(w_1, \ldots, w_k)$ in $R_\alpha$,
  \[
    \vartheta_\alpha(w) \isnd g(\vartheta_\alpha(w_1), \ldots, \vartheta_\alpha(w_k)).
  \]
\end{itemize}
\end{definition}

\begin{example}\label{sb:ex-env}
Let $g$ be a binary function symbol, and let $\alpha$ be a node of $\pi$ such that exactly $n \ge 1$ of the other nodes on the path from $\alpha$ to the root are \RSub nodes, each with the substitution $[g(x, x)/x]$.
Let $p_1, \ldots, p_n$ be the nodes of $\Tg(\pi)$ for the term $g(x, x)$ at these \RSub nodes, in the order of increasing depth.
Then
\[
  p_1 \isnd g(\pe, \pe), \qquad p_{j+1} \isnd g(p_j, p_j) \quad (1 \le j < n), \qquad \eta_\alpha(x) = p_n .
\]
The unfolding of $p_n$ has $2^n$ occurrences of $\EmpSeq$.
\end{example}

\begin{lemma}[$S^1_2$]\label{sb:lem-env}
$\Tg(\pi)$ is a term DAG with labels in $\mathcal{F}$.
Besides $\pe$, it has at most one node for each occurrence of a function symbol in the lists $\MANY{v}_\alpha$ of the \RSub nodes $\alpha$ of $\pi$, and $\mathbf{l}(\Tg(\pi))$ is bounded by a polynomial in $\mathbf{l}(\pi)$.
\end{lemma}

\begin{proof}
The derivation $\pi$ is finite and its relation ``is a premise of'' has no cycle, so the parents lead from every node to the root, and every node has a depth.
By Definition~\ref{sb:def-env} and induction on the depth of $\alpha$, $\eta_\alpha(y)$ is $\pe$ or a node $\vartheta_{\alpha'}(w)$ for an \RSub node $\alpha'$ of smaller depth than $\alpha$.
Hence each child of a node $\vartheta_\alpha(w)$ is $\pe$, or $\vartheta_\alpha(w')$ for a proper subterm $w'$ of $w$, or $\vartheta_{\alpha'}(w')$ for an \RSub node $\alpha'$ of smaller depth than $\alpha$.
So the pair of the depth of $\alpha$ and the size of $w$ decreases lexicographically from a node $\vartheta_\alpha(w)$ to its children other than $\pe$, and the relation ``is a child of'' has no cycle.
Each member of $R_\alpha$ is the subterm at an occurrence of a function symbol in $\MANY{v}_\alpha$, which gives the bound on the number of the nodes.
The labels other than $\EmpSeq$ occur in $\pi$, so $\mathbf{l}(\Tg(\pi))$ is bounded by a polynomial in $\mathbf{l}(\pi)$.
\end{proof}

\begin{definition}[$\rho_\alpha$ and $D(\pi)$]\label{sb:def-D}
For a node $p$ of $\Tg(\pi)$, $\kk_p$ stands for the constant $\kk_{\Tg(\pi),p}$ (Definition~\ref{sb:def-axp}, Lemma~\ref{sb:lem-env}).
For a node $\alpha$ of $\pi$, $\rho_\alpha$ is the closing map on $Y$ with $\rho_\alpha(x) := \kk_{\eta_\alpha(x)}$.
$D(\pi)$ consists of the following nodes, each with a rule and an equation and without premises, and a fixed one of them is its root:
\begin{itemize}
\item[(D1)] a node with the rule \RAx and the equation $\clm{t}{\rho_\alpha} = \clm{u}{\rho_\alpha}$ for every \RAx node $\alpha$ of $\pi$, where ${} \implies t = u$ is the sequent of $\alpha$;
\item[(D2)] a node with the rule \RAx and the defining equation \eqref{sb:eq-kdef} of $\kk_p$ for every node $p$ of $\Tg(\pi)$;
\item[(D3)] a node with the rule \RRe and the equation $\clm{t}{\rho_\alpha} = \clm{t}{\rho_\alpha}$ for every node $\alpha$ of $\pi$ and every $t$ that is a term of $\alpha$ or, if $\alpha$ is an \RSub node, a member of $\MANY{v}_\alpha$.
\end{itemize}
\end{definition}

\begin{lemma}[$S^1_2$]\label{sb:lem-M}
$D(\pi)$ is a DAG-like derivation of $\PET(\Axp)$, and its length is bounded by a polynomial in $\mathbf{l}(\pi)$.
The relation $\simeq_{D(\pi)}$ of Definition~\ref{s12:def-cong}, with $\Fp$, $\Axp$ and $\Defsp$ in place of $\mathcal{F}$, $\Ax$ and $\Defs$, is a congruence on $\ST(D(\pi))$ that relates the two sides of every equation of (D1) and (D2).
\end{lemma}

\begin{proof}
By Lemma~\ref{sb:lem-axp}, Lemma~\ref{sb:lem-pet} and Theorem~\ref{s12:thm} apply to $\Fp$, $\Axp$ and $\Defsp$.
Let $\alpha$ be an \RAx node of $\pi$ with the sequent ${} \implies t = u$.
The outermost symbol $f$ of $t$ is in $\mathcal{F} \setminus \Basis$ and $\Defsp(f) = \Defs(f)$, so $t = u$ satisfies $\InstP$, and so does the equation of (D1) by Lemma~\ref{sb:lem-pet}(1).
The equation of (D2) is the member of $\Defsp(\kk_p)$, and $\pe$ is a node of $\Tg(\pi)$.
So $D(\pi)$ is a DAG-like derivation of $\PET(\Axp)$, and Theorem~\ref{s12:thm} (T1), (T3) gives the assertion on $\simeq_{D(\pi)}$.
For the bound on the length, let $\lambda := \mathbf{l}(\pi)$.
The length of a constant $\kk_p$ is bounded by a polynomial in $\mathbf{l}(\Tg(\pi))$, and hence in $\lambda$ by Lemma~\ref{sb:lem-env}.
The length of a member of $\mathcal{F}$ in $\Fp$ is at most its length in $\mathcal{F}$ plus $1$.
An equation of (D1) or (D3) results from at most two terms of $\pi$ by replacing each occurrence of a variable by a constant $\kk_p$.
An equation of (D2) consists of a label $g$ of $\Tg(\pi)$ and at most $1 + \ar(g)$ constants $\kk_q$.
If $g \ne \EmpSeq$, then $g$ occurs in $\pi$ with its arguments, so $\ar(g) \le \lambda$.
So every equation of $D(\pi)$ has a length bounded by a polynomial in $\lambda$.
The number of the nodes of (D1) and (D3) is at most twice the number of the occurrences of terms in the sequents and lists of $\pi$, which is at most $2\lambda$.
The number of the nodes of (D2) is the number of the nodes of $\Tg(\pi)$, which is at most $\lambda + 1$ by Lemma~\ref{sb:lem-env}.
The nodes of $D(\pi)$ have no premises, so $\mathbf{l}(D(\pi))$ is bounded by a polynomial in $\lambda$.
\end{proof}

\begin{definition}[Truth at a node]\label{sb:def-true-at}
$\simeq$ is the relation $\simeq_{D(\pi)}$ of Lemma~\ref{sb:lem-M}.
For a node $\alpha$ of $\pi$, ${} \models_\alpha \psi$ stands for $(\simeq, \rho_\alpha) \models \psi$, and $\psi$ is then \emph{true at $\alpha$}.
\end{definition}

\begin{lemma}[$S^1_2$]\label{sb:lem-sub}
Let $\alpha$ be an \RSub node of $\pi$ with the premise $\alpha'$, and let $\MANY{x} = x_1, x_2, \ldots$ and $\MANY{v} = v_1, v_2, \ldots$ be the lists $\MANY{x}_\alpha$ and $\MANY{v}_\alpha$.
\begin{enumerate}
\item For every subterm $w$ of a member of $\MANY{v}$, $\kk_{\vartheta_\alpha(w)} \simeq \clm{w}{\rho_\alpha}$.
\item For every subterm $t'$ of a term of $\alpha'$, $\clm{t'}{\rho_{\alpha'}} \simeq \clm{t'[\MANY{v}/\MANY{x}]}{\rho_\alpha}$.
\item For every formula $\psi$ that occurs in the sequent of $\alpha'$, ${} \models_{\alpha'} \psi$ if and only if ${} \models_\alpha \psi[\MANY{v}/\MANY{x}]$.
\end{enumerate}
\end{lemma}

\begin{proof}
By Lemma~\ref{sb:lem-M}, $\simeq$ is a congruence on $\ST(D(\pi))$.
The terms of the proof are in $\ST(D(\pi))$.
This holds for $\kk_p$ and the right-hand side of \eqref{sb:eq-kdef} by (D2), and for $\clm{w}{\rho_\alpha}$, $\clm{t'}{\rho_{\alpha'}}$ and $\clm{t'[\MANY{v}/\MANY{x}]}{\rho_\alpha}$ by (D3), since $t'[\MANY{v}/\MANY{x}]$ is a subterm of a term of $\alpha$.

(1) By induction on the size of $w$.
If $w$ is a variable $y$, then $\vartheta_\alpha(y) = \eta_\alpha(y)$ by Definition~\ref{sb:def-env}, and $\clm{y}{\rho_\alpha}$ is $\kk_{\eta_\alpha(y)}$.
Let $w = g(w_1, \ldots, w_k)$, so that $\vartheta_\alpha(w) \isnd g(\vartheta_\alpha(w_1), \ldots, \vartheta_\alpha(w_k))$ by Definition~\ref{sb:def-env}.
The equation of (D2) for this node, the induction hypothesis and the congruence property give
\[
  \kk_{\vartheta_\alpha(w)} \simeq g(\kk_{\vartheta_\alpha(w_1)}, \ldots, \kk_{\vartheta_\alpha(w_k)}) \simeq g(\clm{w_1}{\rho_\alpha}, \ldots, \clm{w_k}{\rho_\alpha}) = \clm{w}{\rho_\alpha}.
\]

(2) By induction on the size of $t'$.
The node $\alpha$ is the parent of $\alpha'$, so for $t' = x_q$, Definition~\ref{sb:def-env} and (1) give
\[
  \clm{x_q}{\rho_{\alpha'}} = \kk_{\eta_{\alpha'}(x_q)} = \kk_{\vartheta_\alpha(v_q)} \simeq \clm{v_q}{\rho_\alpha} = \clm{x_q[\MANY{v}/\MANY{x}]}{\rho_\alpha}.
\]
For another variable $y$, $\eta_{\alpha'}(y) = \eta_\alpha(y)$, and the two terms are the same.
For $t' = g(t_1, \ldots, t_k)$, the induction hypothesis and the congruence property apply.

(3) For an equation $t = u$, (2) for $t$ and $u$ gives the equivalence.
For the other formulas, it follows by induction on the size of $\psi$, since the substitution commutes with the connectives.
\end{proof}

\begin{proposition}[$S^1_2$]\label{sb:prop-sound}
${} \models_\alpha \Gamma_\alpha \implies \Delta_\alpha$ for every node $\alpha$ of $\pi$.
\end{proposition}

\begin{proof}
By induction on the height of $\alpha$, where the essential case is that of an \RSub node $\alpha$, with the premise $\alpha'$.
The members of $\Gamma_\alpha$ and of $\Delta_\alpha$ are the formulas $\psi[\MANY{v}_\alpha/\MANY{x}_\alpha]$ for the members $\psi$ of $\Gamma_{\alpha'}$ and of $\Delta_{\alpha'}$.
By Lemma~\ref{sb:lem-sub}(3), $\psi[\MANY{v}_\alpha/\MANY{x}_\alpha]$ is true at $\alpha$ if and only if $\psi$ is true at $\alpha'$, so $\Gamma_\alpha \implies \Delta_\alpha$ is true at $\alpha$ by the induction hypothesis.
If $\alpha$ is an \RAx node, then its sequent is ${} \implies t = u$, and $\clm{t}{\rho_\alpha} \simeq \clm{u}{\rho_\alpha}$ by Lemma~\ref{sb:lem-M}.
For the other rules, $\alpha$ is the parent of each of its premises $\alpha'$ and is not an \RSub node, so $\eta_{\alpha'} = \eta_\alpha$ by Definition~\ref{sb:def-env}, and truth at $\alpha'$ is truth at $\alpha$.
By (D3), $\clm{t}{\rho_\alpha} \in \ST(D(\pi))$ for every term $t$ of $\alpha$ and of its premises, so Lemma~\ref{sb:lem-pet}(3) applies to $\simeq$ and $\rho_\alpha$ by Lemma~\ref{sb:lem-M}.
\end{proof}

\begin{theorem}\label{sb:thm-A}
$\Sot$ proves that, for every tree-like derivation $\pi$ of \TRDS and all distinct closed terms $c$, $c'$ over $\Basis$, the sequent of the root of $\pi$ is not ${} \implies c = c'$.
In particular, $S^1_2 \vdash \TRDS \ntree c = c'$ for distinct closed terms $c$, $c'$ over $\Basis$, and $S^1_2 \vdash \Con(\TRDS)$.
\end{theorem}

\begin{proof}
The proof of Theorem~\ref{sb:thm-dag} applies with $\PrfS$, Proposition~\ref{sb:prop-sound}, the closing map $\rho_\alpha$ of the root $\alpha$, $\simeq$, (D3) and $D(\pi)$ in place of $\DPrfT$, Proposition~\ref{sb:prop-sound-eps}(2), $\rhoeps$, $\simeps$, (E2) and $\Deps(\pi)$, where Lemma~\ref{sb:lem-pet}(2) holds for $D(\pi)$ by Lemmas~\ref{sb:lem-axp} and~\ref{sb:lem-M}.
\end{proof}

\begin{ack}
The proofs of the main results were found with the assistance of Claude (Anthropic), in particular Claude Fable 5.2 and Claude Opus 5.5, on problems and directions set by the author.
The author checked the proofs, directed their rewriting into the present form, and takes full responsibility for the content.
\end{ack}

\end{document}